\documentclass{amsart}
\usepackage{amsmath,amssymb,amsthm,booktabs}
\usepackage{times}
\usepackage[bookmarksnumbered=true,hidelinks]{hyperref}

\makeatletter
\renewcommand{\paragraph}{\@startsection{paragraph}{4}%
  \z@\z@{-\fontdimen2\font}%
  {\normalfont\bfseries}}
\makeatother

\theoremstyle{plain}
\newtheorem{theorem}{Theorem}[section]
\newtheorem{lemma}[theorem]{Lemma}
\newtheorem{proposition}[theorem]{Proposition}
\newtheorem{corollary}[theorem]{Corollary}
\newtheoremstyle{boldremark}
  {.5\topsep}{.5\topsep}
  {\normalfont}{}
  {\bfseries}{.}{.5em}{}
\theoremstyle{boldremark}
\newtheorem{remark}[theorem]{Remark}
\theoremstyle{definition}
\newtheorem{example}[theorem]{Example}
\newcommand{\Q}{\mathbb Q}
\newcommand{\F}{\mathbb F}
\newcommand{\Z}{\mathbb Z}
\newcommand{\D}{\mathcal D}
\newcommand{\Tor}{\operatorname{Tor}}

\newcommand{\im}{\operatorname{im}}
\newcommand{\res}{\operatorname{Res}}
\newcommand{\pd}{\operatorname{pd}}
\newcommand{\rr}{\bar r}
\newcommand{\arxiv}[1]{\href{https://arxiv.org/abs/#1}{arXiv:#1}}

\newcommand{\GL}{\operatorname{GL}}

\newcommand{\tor}{\operatorname{tor}}
\newcommand{\PSL}{\operatorname{PSL}}
\begin{document}
\title{Subgroup rigidity over arbitrary fields: surface and limit Groups}
\author{Peng Wang}
\address{School of Information and Navigation, Air Force Engineering University, Xi'an 710077, China}

\email{wangpeng23452026@163.com}



\date{\today}
\begin{abstract}
Let $G$ be locally indicable, with a free normal subgroup of arbitrary rank and amenable quotient. Assume that $k[G]$ admits a Hughes-free division ring for every field $k$. For each subgroup $H\le G$ we identify the torsion of the relative augmentation module $I_G/I_H^G$ with $I_B^G/I_H^G$ for a single overgroup $B$ independent of $k$. The proof uses finite-image representations of the free kernel and the augmentation filtration of a group algebra with an affine action. For limit groups and closed surface groups of negative Euler characteristic, $B$ is the largest finitely generated overgroup minimizing $1-\chi$. For surface groups we give an algorithm for the image rank and show that a proper compressed subgroup fails inertia exactly at full rank, with excess equal to the index minus one along an exhausting normal chain. For limit groups we prove that $L^2$-compression implies $L^2$-independence and classify the implications among ordinary compression, inertia, strong inertia and $L^2$-independence. An example in $\Z^2*\Z$ shows that normalized intersection-rank excess can tend to zero arbitrarily slowly along a normal chain.
\end{abstract}

\maketitle

\section{Introduction}

Let $r(X)$ denote the minimum number of generators of a group $X$. For $H\le G$, set $$\mu_G(H)=\min_{H\le K\le G}r(K),~\rr(X)=\max\{r(X)-1,0\},$$ where we set $\rr(X)=\infty$ if $X$ is infinitely generated. A finitely generated subgroup $H$ is \emph{compressed} in $G$ if $r(H)=\mu_G(H)$. It is \emph{inert} if $r(U\cap H)\le r(U)$ for every finitely generated $U\le G$. For each double coset $UxH\in U\backslash G/H$, choose a representative $x$ and set $J_x=U\cap xHx^{-1}$. We call $H$ \emph{strongly inert} if, for every such $U$, 
$$\mathcal S_G(U,H)=\sum_{UxH\in U\backslash G/H}\rr(J_x)\le\rr(U).$$ Changing $x$ within its double coset conjugates $J_x$ by an element of $U$. We use the commutator convention $[a,b]=aba^{-1}b^{-1}$.

\paragraph{Fixed subgroups.}
Dicks and Ventura studied compression and inertia in connection with fixed subgroups of free group endomorphisms \cite{DV}. For a connected closed surface $S$ with $\chi(S)<0$, let $G=\pi_1(S)$ and let $\mathcal B$ be a family of endomorphisms of $G$. Wu and Zhang \cite[Theorems 1.3--1.4 and Corollary 1.5]{WZ14} proved that $$r(\operatorname{Fix}(\mathcal B))\leq r(G),$$ with equality only if every member of $\mathcal B$ is the identity. If $\mathcal B$ contains a nonsurjective endomorphism, the upper bound improves to $r(G)/2$. They also proved inertia for geometric subgroups and for fixed subgroups of families of epimorphisms. Zhang, Ventura and Wu \cite[Corollary 3.7]{ZVW15} proved that $\operatorname{Fix}(\mathcal B)$ is compressed for every family $\mathcal B$.

Antol\'in and Jaikin-Zapirain proved that retracts of free and surface groups are inert. They deduced inertia for the fixed subgroup of any finite family of endomorphisms in both classes \cite[Theorem 1.4 and Corollary 1.5]{AJ}. Their proof uses $L^2$-independence, which also enters their proof of the strengthened Hanna Neumann conjecture for surface groups. For free products, Lei and Zhang \cite{LZ23} studied finite generation of fixed subgroups of monomorphisms and automorphisms and obtained explicit rank bounds. We return to fixed subgroups in Corollary \ref{fixed}, after determining which compressed subgroups of a closed surface group are inert.

\paragraph{Division rings and independence.}
Fix a field $k$ and let $R_X=k[X]$, $I_X=\ker(R_X\to k)$ for the augmentation ideal, and $R=R_G$. We regard ideals as left modules and put $$I_X^G=R I_X,~ M_G=I_G/I_H^G~(H,X\le G).$$ When $G$ is locally indicable and $k[G]$ admits a Hughes-free division ring, set $D=\D_{k[G]}$ and let $D_X$ be the division closure of $k[X]$ in $D$. The ring $D$ is generated by $k[G]$ as a division ring. Hughes freeness means that whenever $N\trianglelefteq X\le G$ and $X/N$ is infinite cyclic, the distinct powers of a lift of a generator are left linearly independent over $D_N$. We use Hughes's uniqueness theorem and the Linnell property \cite[Theorems 2.3 and 2.5]{JL}. In particular, $D_X$ identifies with $\D_{k[X]}$, and representatives of distinct right cosets $Xg$ are left linearly independent over $D_X$.

The right action on $D$ is multiplication, and dimensions over division rings are taken on the left. Put
$$
 \begin{aligned}
 W_X&=D\otimes_{R_X}I_X,& e(g)&=1\otimes(g-1)\in W_G,\\
 H_i(X;D)&=\Tor_i^{R_X}(D,k),&
 \rho_{G,k}(H)&=\dim_D\im(W_H\to W_G).
 \end{aligned}
$$
We say that $H$ is \emph{independent over $D$} in $G$ if inclusion induces an injection $H_1(H;D)\to H_1(G;D)$. For the limit groups and surface groups considered below, taking $k=\Q$ gives $L^2$-independence in the sense of \cite{AJ}, as explained in Section \ref{fgsec}.

For a free group $F$, Jaikin-Zapirain established $L^2$-subgroup rigidity and the formula $\rho_{F,k}(H)=\mu_F(H)$ for finitely generated $H$ in characteristics zero and two \cite[Theorems 1.1 and 3.12]{J}. For finitely generated subgroups of free groups, compression, inertia, strong inertia and $L^2$-independence are equivalent \cite[Corollaries 1.2 and 3.13]{J}. Le \cite[Theorem 1 and Corollary 2]{Le} proved the torsion identity for free groups over every field, allowing division rings satisfying Property (P1) of \cite[\S2.5]{J}, and deduced the rank formula. We give an alternative proof for Hughes-free division rings and use it to treat free kernels with amenable quotients.

\paragraph{Rigidity over all fields.}
For a left $R$-module $M$ define its $D$-torsion by $$\operatorname{tor}_D M=\ker\!\left(M\xrightarrow{\,z\mapsto 1\otimes z\,}D\otimes_R M\right).$$

\begin{theorem}[Free kernels]\label{introextension}
Let $F$ be a free normal subgroup of arbitrary rank in a locally indicable group $G$. Suppose that $\Gamma=G/F$ is amenable and that $\D_{k[G]}$ exists for every field $k$. Local indicability of $\Gamma$ suffices for both local indicability of $G$ and existence of these division rings. For each $H\le G$ there is a unique subgroup $H\le B\le G$ such that $$\operatorname{tor}_D\!\left(I_G/I_H^G\right)=I_B^G/I_H^G$$ 
simultaneously for all fields $k$, with $D=\D_{k[G]}$. The cardinal $\rho_{G,k}(H)$ is independent of $k$. For every subset $S\subseteq G$, the family $(e(g))_{g\in S}$ is linearly independent over $D$ for one field if and only if it is so for every field.
\end{theorem}

Let $B_G(H)=B$ and call it the \emph{closure} of $H$. Choose a set-theoretic section $q\mapsto s_q$ of $G\to\Gamma$ with $s_1=1$. The extension need not split. The first step identifies $D$ with the Ore division ring of the crossed product 
$$\bigoplus_{q\in\Gamma}D_F s_q,$$
where $D_F$ is the division closure of $k[F]$. The second step recovers $B$ as the stabilizer of zero for the affine action on $W=D\otimes_R M_G$ given by
$$g\ast w=1\otimes\big((g-1)+I_H^G\big)+gw.$$
The augmentation filtration of the group algebra $k[W_{\mathrm{add}}]$ separates the points of the orbit. To recover the entire torsion submodule, we prove that the positive-degree pieces of the associated graded algebra are $D$-torsion-free. This uses finite-image representations of $F$ and stability under tensor products over $k$. A F{\o}lner argument then expresses $\rho_{G,k}(H)$ for finitely generated $H$ in terms of minimum overgroup ranks in an auxiliary free group. Testing finite subsets gives field independence for arbitrary $H$.

Jaikin-Zapirain, Kudlinska and S\'anchez-Peralta \cite[Theorems 1.4, 7.7 and 7.8]{JKS} proved $L^2$-subgroup rigidity and rigidity over $\F_2$ for finitely generated torsion-free virtually free-by-cyclic groups. For finitely generated subgroups in this class they also proved that $L^2$-compression implies $L^2$-independence. In particular, these results apply to closed surface groups of negative Euler characteristic. Corollary \ref{virt} gives a common closure over all fields for torsion-free virtually free-by-cyclic groups. It uses a free normal subgroup whose quotient is virtually abelian and may have torsion.

\paragraph{The Euler characteristic minimum.}
In the rest of the introduction $G$ is either a \emph{limit group}, that is, a finitely generated fully residually free group, or the fundamental group of a connected closed surface of negative Euler characteristic, possibly nonorientable. Both classes satisfy the hypotheses of Theorem \ref{introextension} by Section \ref{fgsec}. For a finitely generated subgroup $X$ define
$$c(X)=1-\chi(X),~ b(X)=\max\{-\chi(X),0\}.$$
Thus $c(1)=b(1)=0$. For a free group $X$ we have $c(X)=r(X)$, whereas a nontrivial free abelian group has $c(X)=1$. For every finitely generated $X\le G$ we will show that
$$\dim_D W_X=c(X),~ \dim_D H_1(X;D)=b(X).$$

\begin{theorem}[The largest minimizer]\label{rig}
For every subgroup $H\leq G$, there is a finitely generated malnormal subgroup $B=B_G(H)$ containing $H$ such that, simultaneously for every field $k$,
$$\rho_{G,k}(H)
=\min_{\substack{H\leq K\leq G\\K\ \mathrm{finitely\ generated}}}c(K) =c(B),~\operatorname{tor}_D(I_G/I_H^G)=I_B^G/I_H^G.$$
The subgroup $B$ contains every minimizing overgroup and is uniquely determined by the torsion identity. It is already the closure of a subgroup generated by at most $\rho_{G,k}(H)$ elements of $H$, and $B=G$ precisely when $\rho_{G,k}(H)=c(G)$.
\end{theorem}

To prove that $B$ is finitely generated we study its intrinsic homology. For a subgroup $X$ of a limit group, Proposition \ref{finite} shows that $H_1(X;D)$ is finite-dimensional precisely when $X$ is finitely generated, and vanishes precisely when $X$ is abelian. The proof uses the hierarchy of centralizer extensions and a finiteness lemma for the double cosets of maximal abelian subgroups.

For a finitely generated subgroup $H$ put $\delta_G(H)=c(H)-c(B_G(H))$. The intersections $J_x$ in the next theorem are finitely generated by \cite[Corollary 0.4]{Dah} for limit groups and \cite[Theorem 1.1]{AJ} for surface groups.

\begin{theorem}[Euler characteristic and independence]\label{euler}
For finitely generated $H\leq G$, the following conditions are equivalent.
\begin{enumerate}
  \item $H$ is $L^2$-independent in $G$.
  \item $b(H)\leq b(K)$ for every finitely generated $H\leq K\leq G$.
  \item $b(U\cap H)\leq b(U)$ for every finitely generated $U\leq G$.
  \item $\sum_{UxH}b(J_x)\leq b(U)$ for every finitely generated $U\leq G$, where $J_x=U\cap xHx^{-1}$ and $x$ ranges over representatives of the double cosets $UxH$.
  \item For every finitely generated $U\leq G$ and every field $k$, the sum of the maps induced by inclusion
  $$\bigoplus_{UxH}H_1(J_x;D_U)\longrightarrow H_1(U;D_U)$$
  is injective.
\end{enumerate}
For each field $k$ we have
$$\dim_D\ker\bigl(H_1(H;D)\longrightarrow H_1(G;D)\bigr)=\delta_G(H).$$
\end{theorem}

\paragraph{$L^2$-compression in limit groups.}
Theorem \ref{euler} answers \cite[Problem 2]{JKS} affirmatively for limit groups. Let $G$ be a limit group and suppose that $H\le G$ is $L^2$-compressed, that is,
$$b_1^{(2)}(H)\le b_1^{(2)}(K)~\mathrm{for~every~finitely~generated~} K \mathrm{~with~} H\le K\le G.$$
By Section \ref{fgsec}, the first $L^2$-Betti number $b_1^{(2)}(X)$ equals $b(X)$ for every finitely generated $X\le G$. Taking $K=G$ gives $b_1^{(2)}(H)\le b(G)<\infty$, so Proposition \ref{finite} over $\Q$ shows that $H$ is itself finitely generated. The displayed inequality is therefore condition (2) of Theorem \ref{euler}, and (1) gives $L^2$-independence.

For limit groups the proof of simultaneous injectivity uses the $L^2$-Hall property, proved by Brown and Kharlampovich \cite[Corollary 28]{BKh}. Fisher and Morales gave another proof \cite[Theorem B]{FM} and established a strengthened Hanna Neumann inequality in terms of reduced Euler characteristic. For surface groups we use the projective dimension argument of Antol\'in and Jaikin-Zapirain \cite[Propositions 5.1--5.2]{AJ}, keeping all double cosets as in the free group argument of \cite[Proposition 2.10]{J}.

\paragraph{Closed surface groups.}
Finite index subgroups of a closed surface group satisfy $c(K)=r(K)-1$, whereas finitely generated infinite index subgroups satisfy $c(K)=r(K)$. This difference accounts for the threshold in the next theorem.

\begin{theorem}[Closed surface groups]\label{inertia}
Let $G=\pi_1(S)$ for a connected closed surface $S$ with $\chi(S)<0$, and put $m=r(G)=2-\chi(S)$. For every subgroup $H\le G$ and every field $k$,
\begin{equation}\label{surfaceformula}
 \rho_{G,k}(H)=\min\{\mu_G(H),m-1\}.
\end{equation}
If $\mu_G(H)<m-1$, then $B_G(H)$ is the largest overgroup of $H$ of minimum generator rank. If $\mu_G(H)\ge m-1$, then $B_G(H)=G$. For finitely generated $H\leq G$, the following are equivalent.
\begin{enumerate}
  \item $H$ is strongly inert.
  \item $H$ is inert.
  \item $H$ is $L^2$-independent in $G$.
  \item Either $H=G$, or $H$ is compressed and $r(H)<m$.
\end{enumerate}
If $H$ is a proper subgroup with $r(H)=m$, there is a strictly descending chain of finite-index normal subgroups $N_i\trianglelefteq G$ with $\bigcap_i N_i=1$ such that, for every $i$,
$$HN_i=G~\mathrm{and}~r(H\cap N_i)-r(N_i)=[G:N_i]-1.$$
\end{theorem}

Thus every proper subgroup of rank $m$ fails both forms of inertia and is dependent over every field, even when it is compressed. The strict rank bound of Wu and Zhang excludes this case for proper fixed subgroups. Corollary \ref{fixed} deduces strong inertia and independence over every field for the fixed subgroup of any family of endomorphisms. Corollary \ref{algorithm} computes the rank in formula \eqref{surfaceformula} and decides membership in $B_G(H)$ by calculations in free groups of finite rank.

\paragraph{Limit groups.}
A limit group admits a free normal subgroup with torsion-free nilpotent quotient. In this case a positive defect can be detected by intersections with finite index subgroups of the closure.

\begin{theorem}[Limit groups]\label{rank}
Let $G$ be a limit group and let $H\leq G$ be finitely generated. Then
$$
\begin{aligned}
  \mathrm{strongly~inert}
  &\Longrightarrow \mathrm{inert}\\
  &\Longrightarrow
  \bigl(\mathrm{compressed~and~}L^2\mbox{-}\mathrm{independent}\bigr).
\end{aligned}
$$
If $H$ is nonabelian and $B=B_G(H)$, there is a descending chain $N_i\trianglelefteq B$ of finite index subgroups with $\bigcap_iN_i=1$ and $HN_i=B$ such that
$$\lim_i\frac{r(H\cap N_i)-r(N_i)}{[B:N_i]}=\delta_G(H).$$
If $H$ is free, then inertia, strong inertia and $L^2$-independence are equivalent.
\end{theorem}

The chains in Theorems \ref{inertia} and \ref{rank} arise from the same construction (Lemma \ref{chaincriterion}). For surface groups we use a faithful representation in $\operatorname{PGL}_2(\Q)$. For limit groups we use full residual freeness to obtain free images in $\PSL_2(\Z)$ in which the image of $H$ remains nonabelian. In both cases reduction modulo suitable primes gives simple quotients $\PSL_2(\F_p)$ onto which $H$ surjects. The rank-gradient theorem of Bridson and Kochloukova \cite[Theorem A(1)]{BK} then gives the limit.

Section \ref{examples} realizes all six patterns allowed by Theorem \ref{rank} inside $G=\langle a,b\mid[a,b]=1\rangle*\langle t\rangle$. In particular, $H=\langle a^2,b,t\rangle$ is compressed and independent, with $B_G(H)=G$ and $\delta_G(H)=0$, yet it fails inertia. For this fixed pair we construct a descending chain of finite-index normal subgroups $N_i$ with $\bigcap_i N_i=1$ and $HN_i=G$ such that
$$r(H\cap N_i)-r(N_i)\longrightarrow\infty,\mathrm{~and~}\frac{r(H\cap N_i)-r(N_i)}{[G:N_i]}\longrightarrow0.$$
For any prescribed $f(d)=o(d)$ with $f\ge0$, the chain can be chosen so that the excess is at least $f([G:N_i])$ for all sufficiently large $i$ (Proposition \ref{slow}).

Sections \ref{torsion} and \ref{translate} prove Theorem \ref{introextension} and give a finite-window version of the rank formula. Section \ref{fgsec} proves Theorem \ref{rig}. We prove the restriction assertion of Theorem \ref{euler} for limit groups in Section \ref{rest} and for surface groups in Section \ref{restriction}. Sections \ref{modules}--\ref{action} prove Theorem \ref{inertia}, and Sections \ref{normal} and \ref{examples} treat Theorem \ref{rank} and its sharpness. Appendix \ref{padic} gives a congruence refinement of the rational holonomy construction.

\section{Free kernels and amenable quotients}\label{torsion}

Consider an extension
$$1\longrightarrow F\longrightarrow G\xrightarrow{\pi}\Gamma\longrightarrow1.$$
Assume that $F$ is free of arbitrary rank, $\Gamma$ is amenable, $G$ is locally indicable and $k[G]$ admits a Hughes-free division ring for every field $k$. Recall that a group is locally indicable if every nontrivial finitely generated subgroup maps onto $\Z$. If $\Gamma$ is locally indicable, then so is $G$. A nontrivial finitely generated subgroup of $G$ either has nontrivial image in $\Gamma$ or lies in $F$. In the latter case it is free. Since free groups are Lewin groups, \cite[Theorems 1.1 and~3.7(3)]{HU} give the required division rings whenever the quotient is locally indicable. We allow torsion in $\Gamma$ for the application in Corollary \ref{virt}. Fix $H\le G$ and lifts $s_q$ of $q\in\Gamma$ with $s_1=1$.

Let $A=k[F]$ and $E=D_F$. Normality of $F$ implies that $G$ normalizes $E$. By the Linnell property \cite[Theorem 2.5]{JL}, the following crossed product inside $D$ is a direct sum.
$$S_0=\bigoplus_{q\in\Gamma}E s_q\ \subseteq D,~D=\operatorname{Frac}(S_0).$$
We have $s_qs_rs_{qr}^{-1}\in F$ for any choice of lifts. To prove the assertion on fractions, take nonzero $a,b\in S_0$ with joint support in a finite set $K$ containing $1$. Choose a nonempty finite $\Omega$ with $|\Omega K|<2|\Omega|$ by amenability. The left $E$-linear map $(x,y)\mapsto xa-yb$ on pairs supported in $\Omega$ has nontrivial kernel. This gives a common left multiple. A left F{\o}lner set and right coefficients give the opposite side. The fraction ring in $D$ contains $R$ and hence equals $D$. Restriction and Hughes uniqueness identify $D_X$ with $\D_{k[X]}$. We use row coordinates for free left modules, so matrices act on the right.

We derive the vanishing statements of \cite[Lemmas 7.3--7.4]{JKS} directly from the free kernel and Ore localization.

\begin{lemma}\label{vanish}
If a left $R$-module $N$ embeds in a left $D$-space, then $\Tor_i^R(D,N)=0$ for $i>0$. For every left $R$-module $M$, we have $\Tor_i^R(D,M)=0$ for $i\ge2$ and $D\otimes_R\tor_D M=0$.
\end{lemma}
\begin{proof}
The Ore localization $D$ is right flat over $S_0$. Coset normal form gives $E\otimes_A R\simeq S_0$ as $(E,R)$-bimodules. Restricting an $R$-projective resolution to $A$ preserves projectivity since $R$ is left free over $A$.
Thus
$$\Tor_i^R(D,N)\simeq D\otimes_{S_0}\Tor_i^R(S_0,N),~ \Tor_i^R(S_0,N)\simeq \Tor_i^A(E,N).$$
The second isomorphism is of left $E$-spaces. The restriction of $N$ embeds in an $E$-space. The group algebra $A$ of the free group $F$ is a free ideal ring and hence hereditary. Its universal division ring is $E$ by \cite[Theorem 1.1]{HU}. Degree one vanishes by \cite[Proposition 3.2]{QF} and higher degrees by heredity. The latter vanishing holds for every $M$, with no embedding condition.

Set $T_0=\tor_D M$. The quotient $M/T_0$ embeds into $D\otimes_R M$, so $\Tor_1^R(D,M/T_0)=0$. Hence $D\otimes_R T_0\to D\otimes_R M$ is injective. For $z\in T_0$ the image of $1\otimes z$ is zero by definition, so $D\otimes_R T_0=0$.
\end{proof}

A left $R$-module $P$ is \emph{$D$-torsion-free} if it embeds in a left $D$-space. Equivalently, the natural map $P\to D\otimes_R P$ is injective. This property passes to submodules, direct sums and directed unions. For the last assertion, tensor products commute with directed colimits, so any element that maps to zero in the limit already maps to zero at some stage. On tensor products over $k$ we use the diagonal action $g(z\otimes v)=gz\otimes gv$.

\begin{lemma}\label{twist}
Let $F$ be a free group, $A=k[F]$ and $E=\D_{k[F]}$. For any left $A$-module $V$, the module $E\otimes_k V$ is $E$-torsion-free for the indicated action.
\end{lemma}
\begin{proof}
We use ultraproducts with respect to ultrafilters containing every tail of a directed index set. Such an ultrafilter exists by the finite intersection property. Two sequences represent the same element if they agree on a set in the ultrafilter. An ultraproduct of division rings is a division ring, since one can invert a nonzero class by taking inverses wherever its entries are nonzero.

First let $V=k^n$ with action $\tau:F\to\GL_n(k)$ of finite image. Put $L=\ker\tau$ and $E_L=\D_{k[L]}$. By coset independence \cite[Theorem 2.5]{JL} and normality, 
$$E=\bigoplus_{sL\in F/L}sE_L.$$
This sum is a subring of $E$, finite dimensional on the right over $E_L$. Left multiplication by a nonzero element is injective and thus onto, so the sum is a division ring containing $A$. Normality allows us to move the coefficients to the right. Extend the action to $E$ by
$$(s a)\cdot(d\otimes v)=s a d\otimes\tau(s)v~(a\in E_L).$$
Since $\tau$ is trivial on $L$, this action is well defined on each coset summand. If $a,b\in E_L$, then
$$(sa)(tb)=st(t^{-1}at)b,~t^{-1}at\in E_L.$$
The two successive actions give $satbd\otimes\tau(s)\tau(t)v$, exactly the action of the product. The unit acts as the identity and restriction to $F$ recovers the prescribed action. In particular, the lemma holds in finite dimension over every finite field.

To handle finite-dimensional representations over an arbitrary field $k$, we first embed $k$ into an ultraproduct of finite fields $k_i$. Index by finite subsets of $k$ and use an ultrafilter containing every tail under inclusion. For each such subset take the subring generated by it and the inverses of its nonzero entries. A maximal ideal has finite residue field. To see this, a field finitely generated as a ring in positive characteristic is finite by Zariski's lemma. In characteristic zero the same lemma would make it a number field, and its ring generators would all be integral over $\Z[1/m]$ for some $m\ne0$. This precludes containing $1/p$ for a prime $p\nmid m$. Reducing the specified entries and filling unspecified positions arbitrarily gives the embedding since every field operation involves only finitely many entries.

Let $E_i=\D_{k_i[F]}$ and fix that ultrafilter $\mathcal U$. In the division ring $\prod_{\mathcal U}E_i$ the sequences of corresponding group elements and the embedded $k$ generate a copy of $A$ as a ring. The linear independence of finitely many distinct group elements holds in each coordinate. Its division closure is Hughes-free. For $N\trianglelefteq X\le F$ with $X/N$ infinite cyclic, any finite list of coefficients from the division closure of $k[N]$ is given by finite rational expressions. On a set in $\mathcal U$ all the required inverses exist and the evaluations lie in the corresponding division closures of $k_i[N]$. A relation between distinct powers of a lift therefore has all coefficients zero by coordinatewise Hughes independence. By Hughes uniqueness \cite[Theorem 2.3]{JL}, we obtain an embedding
$$E\hookrightarrow \prod_{\mathcal U} E_i .$$

Let $\tau:F\to\GL_n(k)$ be arbitrary. Represent the matrices of each free generator by matrices over $k_i$, changing singular components to the identity. For each generator the determinant is nonzero on a set in the ultrafilter. Freeness gives representations $\tau_i:F\to\GL_n(k_i)$ in all coordinates, and for each fixed word their ultraproduct agrees with $\tau$. Each $\tau_i$ has finite image. In a fixed basis of $k^n$ the preceding embedding gives an injective $A$-map
$$E\otimes_k k^n\longrightarrow \prod_{\mathcal U}(E_i\otimes_{k_i} k_i^n).$$
Denote the embedding of division rings by $\iota$ and use column vectors for the matrices of $\tau$. Let $v_1,\ldots,v_n$ and $v_{1,i},\ldots,v_{n,i}$ be the respective standard bases. For $z=\sum_j d_j\otimes v_j$ and $\iota(d_j)=[(d_{j,i})_i]$, the map is given by
$$z\longmapsto \left[\left(\sum_j d_{j,i}\otimes v_{j,i}\right)_i\right].$$
It is injective by the ordinary coordinates of the underlying additive groups. Give the target its $E$-action by restricting the ultraproduct of the finite-image actions along $\iota$. For each $x\in F$ and coordinate $\ell$ we have
$$\iota\left(\sum_j x d_j\,\tau(x)_{\ell j}\right) =\left[\left(\sum_j x d_{j,i}\,\tau_i(x)_{\ell j}\right)_i\right].$$
The matrix entries are central scalars. This identity proves equivariance under $x$, and the action of $k$ agrees with that on the source. Thus the map is $A$-linear.

Finally, index by finite-dimensional subspaces $P\subseteq V$, with an ultrafilter containing all tails. For each free generator $x$ extend $x:P\cap x^{-1}P\to xP\cap P$ to a linear automorphism of $P$ by completing bases. These choices define an $F$-module $P^{\mathrm{mod}}$ on the underlying space $P$. For $z\in E\otimes_k V$ use its natural copy in $E\otimes_k P^{\mathrm{mod}}$ whenever it belongs there, and zero elsewhere. This gives a $k$-linear injection into the ultraproduct of the model tensors. For each generator and each $z$, all sufficiently large $P$ contain the finitely many vectors used in $z$ and their translates by the generator. Hence the injection is $A$-linear. Each model tensor embeds $A$-linearly into a left $E$-space by the finite-dimensional case. Their ultraproduct is an $E$-space via the diagonal embedding of $E$, which proves the lemma.
\end{proof}

\begin{lemma}\label{stability}
If $N$ is $D$-torsion-free and $V$ is any left $R$-module, then $N\otimes_k V$ is $D$-torsion-free. In particular
$$D\otimes_R Y=0\Longrightarrow\operatorname{Hom}_R(Y,N\otimes_k V)=0 .$$
\end{lemma}
\begin{proof}
It suffices to treat $N=D$, by embedding $N$ into a direct sum of copies of $D$. First take $S_0$ in place of $D$. With $V$ restricted to $F$ there is an isomorphism
$$R\otimes_A(E\otimes_k V)\longrightarrow S_0\otimes_k V,~g\otimes(d\otimes v)\longmapsto gd\otimes gv.$$
It uses the simultaneous action of $F$ on the inner tensor. For $f\in F$ the representatives $gf\otimes(d\otimes v)$ and $g\otimes(fd\otimes fv)$ both map to $gfd\otimes gfv$. The map is bijective on corresponding summands since $R=\bigoplus_q s_q A$, $S_0=\bigoplus_q s_q E$ and $s_q$ acts invertibly on $V$. By Lemma \ref{twist} the inner tensor embeds in a direct sum of copies of $E$. Induction preserves the embedding by right freeness, and $R\otimes_A E\simeq S_0\subseteq D$ by multiplication.

The right Ore condition writes $D$ as the directed union of the left $R$-modules $S_0 b^{-1}$ for $0\ne b\in S_0$. A common right multiple of two denominators gives a common larger module. Right multiplication by $b^{-1}$ commutes with the left $G$-action. Thus every $(S_0 b^{-1})\otimes_k V$ has the property just proved. Pass to the union. The last assertion follows by adjunction into a $D$-space.
\end{proof}

\begin{lemma}\label{prime}
Let $k_0$ be the prime field of $k$ and let $D_0$ be the division closure of $k_0[G]$ in $D$. Multiplication gives an injection
$$k\otimes_{k_0}D_0\hookrightarrow D.$$
Consequently, for every left $D$-space $W$, the $R$-module $k\otimes_{k_0} W$ is $D$-torsion-free when $k$ acts on the first factor and $G$ on the second.
\end{lemma}
\begin{proof}
Take an algebraic closure $K$ of $k$ and let $\widehat D=\D_{K[G]}$. Restriction and Hughes uniqueness identify the division closures over $k$ and $k_0$ in $\widehat D$ with $D$ and $D_0$. Every $\sigma\in\operatorname{Aut}(K/k_0)$ defines a second Hughes-free embedding by applying $\sigma$ to coefficients before the inclusion $K[G]\to\widehat D$. By uniqueness, the two embeddings are intertwined by an automorphism of $\widehat D$ which fixes $G$, hence fixes $D_0$ pointwise.

The common fixed field in $K$ is $k_0$. A transcendental element can be translated by one in a transcendence basis. An algebraic element outside the perfect field $k_0$ has another conjugate and the conjugation extends while fixing a transcendence basis. In each case one extends the resulting map to the algebraic closure. Now take a shortest $K$-linear dependence among $k_0$-independent elements of $D_0$ and normalize the first coefficient to one. Subtracting any conjugate relation gives a shorter relation unless all coefficients are fixed. Hence all coefficients would lie in $k_0$, a contradiction. Choosing a left $D_0$-basis of $W$ and applying the injection on each summand proves the second assertion.
\end{proof}

We now apply Lemma \ref{stability} to the linear part of an affine action.

\begin{theorem}\label{orbit}
For every field $k$ and $H\le G$, let $L=I_H^G$ and let $T$ be the preimage of $\tor_D(I_G/L)$ in $I_G$. Then
$$T=I_B^G,~B=\{g\in G:g-1\in T\}.$$
In particular, $B$ is unique, $W_H\to W_B$ is surjective and $W_B\to W_G$ is injective.
\end{theorem}
\begin{proof}
Put $L=I_H^G$, $T/L=\tor_D(I_G/L)$ and
$$ W=D\otimes_R(I_G/L),~u(g)=1\otimes((g-1)+L).$$
The identity $u(gh)=u(g)+g u(h)$ gives an affine action on the additive group of $W$ by $g\ast w=u(g)+gw$. Its stabilizer at zero is $B=\{g:u(g)=0\}$, which contains $H$. We detect the whole ideal $T$ by this orbit.

Let $k_0$ be the prime field and set $V_1=k\otimes_{k_0}W$, with $k$ acting on the first factor and $G$ on the second. Lemma \ref{prime} gives $D$-torsion-freeness of $V_1$.

\smallskip
\noindent\emph{The affine filtration.}
Let $P=k[W_{\rm add}]$ have basis $[w]$ with $[v][w]=[v+w]$, unit $[0]$ and augmentation ideal $J$. Give $P$ the linear permutation action on this basis coming from the affine action. For each $g\in G$, let $\alpha_g$ denote the algebra automorphism of $P$ induced by $w\mapsto gw$. Then $g$ acts on $P$ by
$$A\longmapsto [u(g)]\,\alpha_g(A).$$
On the basis, this gives
$$[w]\longmapsto [u(g)][gw]=[u(g)+gw].$$
Since $[u(g)]\equiv 1\pmod J$ and $\alpha_g(J)=J$, this action preserves every power $J^n$ and acts on $J^n/J^{n+1}$ through its linear part.

We claim that $\bigcap_{n\ge1}J^n=0$ and that the following isomorphism is equivariant for the linear action of $G$.
$$
\operatorname{gr}_J P\simeq
\begin{cases}
  \operatorname{Sym}_k(V_1),&\operatorname{char}k=0,\\
  \operatorname{Sym}_k(V_1)/(v^p:v\in V_1),&\operatorname{char}k=p>0 .
\end{cases}
$$
In degree one use $1\otimes w\mapsto [w]-[0]\bmod J^2$. The difference between the class for $v+w$ and the sum of the two classes is represented by $([v]-[0])([w]-[0])$. Thus the map is additive in $w$, hence $k_0$-linear, and these classes generate the graded algebra. Every finite support lies in a finite-dimensional $k_0$-subspace $W'\le W$. A linear retraction onto $W'$ induces an augmentation-preserving retraction onto $P'=k[W'_{\mathrm{add}}]$. Consequently $J^n\cap P'=(J\cap P')^n$. It therefore suffices to prove both claims for $P'$.

Choose a $k_0$-basis $w_1,\ldots,w_r$ of $W'$. In characteristic $p>0$ we have
$$ k[X_1,\ldots,X_r]/(X_1^p,\ldots,X_r^p) \xrightarrow{\ \sim\ } P',~X_i\longmapsto [w_i]-[0].$$
The equation $pw_i=0$ gives the relations, the images generate $P'$ and both sides have dimension $p^r$. The augmentation filtration is the degree filtration, and its term of index $r(p-1)+1$ vanishes.

In characteristic zero consider the filtered algebra homomorphism
$$P'\longrightarrow k[[X_1,\ldots,X_r]],~\left[\sum_i a_i w_i\right]\longmapsto\exp\left(\sum_i a_iX_i\right).$$
On the associated graded algebra it sends the degree-one classes of $[w_i]-[0]$ to $X_i$, giving an inverse to the map from the symmetric algebra. To prove injectivity of the power series map, take finitely many distinct exponents and substitute $X_i=c_i t$, choosing $c_i\in k$ so that their values at $(c_1,\ldots,c_r)$ are distinct. For $s$ exponents, the first $s$ derivatives, of orders $0,\ldots,s-1$, evaluated at zero give an invertible Vandermonde matrix. The map is therefore injective. Since the power series filtration is separated, so is the augmentation filtration.

For each $n>0$ the degree $n$ piece $P_n=J^n/J^{n+1}$ has the equivariant injection
$$P_n\longrightarrow V_1\otimes_k P_{n-1},~v_1\cdots v_n\longmapsto \sum_{i=1}^n v_i\otimes\prod_{j\ne i}v_j.$$
In positive characteristic the derivation annihilates the defining $p$th powers and hence descends to the quotient. In basis coordinates, a polynomial in the kernel has every partial derivative zero. Each nonconstant allowed monomial has some positive exponent nonzero in $k$, since the exponents in the truncated algebra are less than $p$. For a fixed partial derivative distinct surviving monomials stay distinct. This proves injectivity even when $p$ divides $n$. Lemma \ref{stability} now makes every $P_n$ for $n>0$ $D$-torsion-free.

\smallskip
\noindent\emph{The orbit kernel.}
The $R$-linear orbit map
$$\Phi:R\longrightarrow P,~g\longmapsto [u(g)]$$
vanishes on $L$. Its kernel is $I_B^G$ because $u(g)=u(h)$ exactly when $gB=hB$ and distinct points index distinct basis elements. We have $\Phi(T)\subseteq J$ by augmentation. Whenever $\Phi(T)\subseteq J^n$ for $n\ge1$, the induced map $T/L\to P_n$ is zero by Lemma \ref{vanish} and adjunction, since $D\otimes_R(T/L)=0$. Thus $\Phi(T)\subseteq J^{n+1}$. Separation gives $T\subseteq I_B^G$. Conversely, $u(b)=0$ means $b-1\in T$, and these elements generate $I_B^G$ as a left ideal. The stabilizer of the class of $1$ in $R/I_B^G$ recovers $B$.

Multiplication identifies $R\otimes_{R_X}I_X$ with $I_X^G$ by right freeness of $R$ over $R_X$. Since $D\otimes_R(T/L)=0$, tensoring $L\to T\to T/L\to0$ gives $W_H\twoheadrightarrow W_B$. In $0\to T\to I_G\to I_G/T\to0$ the last term embeds into $W$, so Lemma \ref{vanish} gives the injection after tensoring.
\end{proof}

\begin{corollary}\label{freeinput}
For any free group $U$, field $k$ and finitely generated $J\le U$,
$$\rho_{U,k}(J)=\mu_U(J).$$
The subgroup supplied by Theorem \ref{orbit} is the largest overgroup of $J$ of this rank.
\end{corollary}
\begin{proof}
Take $F=G=U$ and trivial quotient in Theorem \ref{orbit}. For each $J\le V\le U$ the augmentation ideal of the free group $V$ is free on the differences of a basis. Hence $\dim_D W_V=r(V)$, including infinite rank. Factoring through $W_V$ gives $\rho_{U,k}(J)\le r(V)$. The surjection $W_J\twoheadrightarrow W_B$ and injection $W_B\hookrightarrow W_U$ give equality for $V=B$. If equality holds for any $V$, then $W_J\to W_V$ is onto. Right exactness gives $D\otimes_{k[U]}(I_V^U/I_J^U)=0$, so $I_V^U\subseteq I_B^U$ and $V\le B$ by the coset description.
\end{proof}

\section{Field independence by finite sets of translates}\label{translate}

We use the extension and the notation of Section \ref{torsion}. In particular, $F$ can have infinite rank and no splitting of $\pi$ is required. For related infimum formulas for ranks of translates see Li and Liang \cite[Lemmas 3.2--3.3]{LL}, Jiang and Li \cite[Theorem 1.1]{JLi} and Jaikin-Zapirain \cite[\S2.7, Proposition 2.5]{HU}. Here the translates are in an induced augmentation module. We identify the integer attached to each finite set with an overgroup minimum in a free group. For a finite tuple $\mathbf h=(h_1,\ldots,h_m)$ in $G$, form the free group
$$U=F*F(y_q:q\in\Gamma\setminus\{1\}),~y_1=1.$$
For a nonempty finite $\Omega\subseteq\Gamma$ set
$$f_{q,i}=s_q h_i s_{q\pi(h_i)}^{-1}\in F,~J_\Omega=\langle y_q^{-1} f_{q,i}y_{q\pi(h_i)}:q\in\Omega,\ 1\le i\le m\rangle\le U. $$
In the next formula $H=\langle\mathbf h\rangle$ and the minimum in $\mu_U$ ranges over subgroups of the auxiliary free group.

\begin{theorem}\label{folner}
For every field $k$ we have
$$\displaystyle \rho_{G,k}(H)=\inf_{0<|\Omega|<\infty}\frac{\mu_U(J_\Omega)}{|\Omega|}=\lim_{\Omega}\frac{\mu_U(J_\Omega)}{|\Omega|}.$$
The limit holds along any right F{\o}lner net. The subgroup $B$ in Theorem \ref{orbit} is independent of $k$ for every $H\le G$, including infinitely generated subgroups.
\end{theorem}
\begin{proof}
Let $M=E\otimes_A I_G\simeq S_0\otimes_R I_G$ and $v_i=1\otimes(h_i-1)$. The isomorphism is induced by $E\otimes_A R\simeq S_0$. The $S_0$-action on the second model gives $s_q v_i=1\otimes s_q(h_i-1)$ in the first model. As left $A$-modules we have
$$I_G=I_F\oplus\bigoplus_{q\ne1}A(s_q-1).$$
The coefficients of the nonidentity cosets determine the displayed summands, and the residual term has augmentation zero. The basis differences of $F$ together with the $y_q-1$ form a free basis of $I_U$ over $k[U]$. With $D'=\D_{k[U]}$ we obtain a left $D'$-space isomorphism
$$D'\otimes_E M\ \longrightarrow\ D'\otimes_{k[U]}I_U$$
fixing the basis differences from $F$ and sending $s_q-1$ to $y_q-1$. Here $E$ is identified with the division closure of $A$ in $D'$ by Hughes uniqueness. Under this map $s_qv_i$ becomes
$$(f_{q,i}-1)+f_{q,i}(y_{q\pi(h_i)}-1)-(y_q-1)=y_q(y_q^{-1}f_{q,i}y_{q\pi(h_i)}-1),$$
where $u-1$ denotes its tensor class. Extension from $E$ to $D'$ preserves the dimension of each finite span, as one sees by extending an $E$-basis. Since left multiplication of each vector by a unit preserves its span, the $E$-rank of the translated family equals $\mu_U(J_\Omega)$ by Corollary \ref{freeinput}.

Set $t=\rho_{G,k}(H)$, and reorder so that the first $t$ vectors are independent in $D\otimes_{S_0} M$. All their translates by $s_q$, $q\in\Omega$, are $E$-independent already in $M$ by uniqueness of the crossed product coefficients. Thus the numerator is at least $t|\Omega|$.

For each $i>t$ there is a relation in $M$ 
$$a_i v_i=\sum_{j\le t} b_{ij}v_j,~0\ne a_i\in S_0,~b_{ij}\in S_0.$$ 
First clear common left denominators in the localized relation. The difference in $M$ maps to zero after localization. By the Ore localization criterion, some nonzero element of $S_0$ annihilates this difference on the left. Multiplying by that element gives the asserted relation in $M$. Let $K$ contain $1$ and all coefficient supports, and put $\Omega^-=\{q\in\Omega:qK\subseteq\Omega\}$. The support convention follows from $s_q(e s_h)=(s_q e s_q^{-1})(s_qs_hs_{qh}^{-1})s_{qh}$, with both factors preceding $s_{qh}$ in $E$. Left translating the relations by $s_q$ for $q\in\Omega^-$ gives $(m-t)|\Omega^-|$ independent relations on the formal row indices. In the $i$th extra coordinate the vectors $s_q a_i$ are $E$-independent since $(\sum c_q s_q)a_i=0$ implies $\sum c_q s_q=0$ by the domain property, and each extra coordinate occurs in only its own family.
Consequently,
$$t|\Omega|\le\mu_U(J_\Omega)\le m|\Omega|-(m-t)|\Omega^-|.$$
The right F{\o}lner property gives $|\Omega^-|/|\Omega|\to1$. The two assertions about the infimum and the limit follow.

Finally, by right exactness, $g\in B$ means exactly that $1\otimes(g-1)$ in $W_G$ belongs to the $D$-span of $1\otimes(h-1)$ for $h\in H$. This is equivalent to the existence of a finite tuple in $H$ whose image rank stays the same upon adjoining $g$. Both ranks are independent of $k$ by the formula.
\end{proof}

\begin{corollary}\label{cardinal}
For every $S\subseteq G$, linear independence of $(e_k(g))_{g\in S}$, where $e_k(g)=1\otimes(g-1)\in W_G$, is independent of the field. In particular, $\rho_{G,k}(H)$ is independent of $k$ as a cardinal for every $H\le G$.
\end{corollary}
\begin{proof}
For finite $S$ the span has dimension $\rho_{G,k}(\langle S\rangle)$ by $e_k(xy)=e_k(x)+x e_k(y)$. Independence means that this number equals $|S|$, a field-independent test from Theorem \ref{folner}. Every linear relation uses only finitely many vectors. Thus a maximal independent subset of $H$ for one field is maximal for every field. Its cardinality gives the image dimension, proving the remaining assertion of Theorem \ref{introextension}. For an infinite cardinal, equality of dimensions after adjoining one vector alone would not decide membership in the original span. The finite tests in the preceding proof avoid this issue.
\end{proof}

\begin{corollary}\label{virt}
Let $G$ be torsion-free and virtually free-by-cyclic. The common closure and field-independent ranks of Theorem \ref{introextension} exist for all subgroups of $G$. If $G$ is finitely generated, each such closure is finitely generated.
\end{corollary}
\begin{proof}
Take a finite index subgroup $P\le G$ with a homomorphism to $\Z$ having free kernel $L$. If the original cyclic quotient is finite, take its free kernel as $P$ and the zero map on $P$. Let $P_0$ be its normal core in $G$ and let $F=\bigcap_{g\in G}gLg^{-1}$. Only finitely many distinct conjugates occur since $P$ normalizes $L$. Thus $F\trianglelefteq G$ is free as a subgroup of $L$, and $F\le P_0$. Restrict the conjugates of the homomorphism to $P_0$. Their product has kernel $F$, so $P_0/F$ embeds in a finite product of copies of $\Z$. Hence $G/F$ is virtually abelian and amenable.

If $G$ is countable, local indicability and the existence of Hughes-free division rings over all fields follow from \cite[Lemma 6.3 and Theorem 6.4]{JKS}. For arbitrary $G$, every finitely generated subgroup $X$ is again in this class, using $X\cap P$ and the restricted character (a trivial image gives a free subgroup). This implies local indicability. For each field, form the directed union of the Hughes-free division rings of the $X$. For $X\le Y$ the division closure of $k[X]$ in $\D_{k[Y]}$ is Hughes-free, and uniqueness gives compatible embeddings since they are prescribed on division generators. The union is a division ring generated by $k[G]$. For any $N\trianglelefteq Y\le G$ with $Y/N$ infinite cyclic, a putative dependence among powers of a lift uses only finitely many rational expressions over $k[N]$. The lift and the finitely many group elements in those expressions generate a subgroup $X\le Y$ with $X/(X\cap N)\cong\Z$. Hughes freeness for $X$ rules out the dependence. Thus Theorem \ref{introextension} applies.

For finitely generated $G$, the division ring is coherent as a $k[G]$-module by \cite[Proposition 6.5(i)]{JKS}. The finite generation assertion now follows from \cite[Corollary 7.6]{JKS}. Explicitly, $I_G/I_B^G$ embeds in a $D$-space, so \cite[Lemma 7.5]{JKS} gives finite generation of $I_B^G$ inside the finitely generated module $I_G$. A finite list of generators uses only finitely many differences $b-1$ with $b\in B$. For the subgroup $B'$ generated by the corresponding $b$ we get $I_{B'}^G=I_B^G$, hence $B'=B$ by the coset description.
\end{proof}

\begin{remark}
For example, the conclusion applies to an arbitrary free kernel with quotient $\Z^a$, including nonsplit extensions, and to amenable locally indicable nonabelian quotients. In Theorem \ref{folner} the minimum is computed in $U$. An identification with the minimum rank of an overgroup in $G$ requires additional information on its subgroups.
\end{remark}

\begin{proposition}\label{finitewin}
Suppose in addition that $G$ has a finite presentation on $h$ generators. Use the left Fox rule $\partial(uv)=\partial u+u\partial v$ with derivatives evaluated in $k[G]$. Stack the relator rows and the rows for the tuple $\mathbf h$ in a matrix $P$. Let $a$ denote the $D$-rank of the relator rows and put $t=\rho_{G,k}(H)$. Choose a finite set $K\subseteq\Gamma$ containing $1$ and the projected supports of all entries of $P$. For every finite nonempty $\Omega$,
$$0\le \mu_U(J_\Omega)-t|\Omega|\le (a+t)\big(|\Omega K|-|\Omega|\big).$$
When $\Gamma=\Z$, put $w=\max K-\min K$, $u_0=0$ and $u_n=\mu_U(J_{\{0,\ldots,n-1\}})$. Then $u_n=tn+c$ for all $n\ge (a+t)w$, for some integer $0\le c\le (a+t)w$. Furthermore $t=\lfloor u_n/n\rfloor$ whenever $n>hw$.
\end{proposition}
\begin{proof}
The augmentation ideal has the Fox presentation by the relator rows. This follows from exactness at the one-cells of the simply connected presentation cover. After tensoring, $M$ is the quotient of $S_0^h$ by their left $S_0$-span and $P$ has $D$-rank $a+t$. Project its $D$-row space injectively to $a+t$ pivot coordinates. The rows of $s_qP$, $q\in\Omega$, project into a left $E$-space of dimension $(a+t)|\Omega K|$. The kernel of the map from this row span to $M$ contains the $|\Omega|$ translates of each of $a$ independent relator rows. These $a|\Omega|$ rows are $E$-independent by the crossed product normal form. The remaining dimension is $\mu_U(J_\Omega)$ by the proof of Theorem \ref{folner}. This gives the upper estimate, and the lower estimate was proved there.

For intervals the error is bounded by $(a+t)w$. Left multiplication by a lift of $1\in\Z$ is a semilinear bijection and translates each family of spans by one, up to invertible left coefficients. Submodularity of dimension for two consecutive translates of an interval of length $n$ gives $2u_n\ge u_{n-1}+u_{n+1}$. Then the integer increments decrease weakly to $t$, by the limit formula. Each increment larger than $t$ adds at least one to the error. There are at most $(a+t)w$ such increments, all at the beginning. Finally, $a+t\le h$ gives $0\le u_n-tn<n$ whenever $n>hw$, proving the floor formula.
\end{proof}

\section{Finite generation and the minimum}\label{fgsec}

Kochloukova's theorem \cite{Koc}, also recorded in \cite[Remark 6.4]{FM}, gives a normal free subgroup $F$ of every limit group $G$ with torsion-free nilpotent quotient $\Gamma$. In the free abelian case take $F=1$. Nilpotent groups are amenable by their central series. Every nontrivial finitely generated subgroup $P$ of $\Gamma$ is infinite and nilpotent. If its abelianization were finite, each lower central factor would be finite, being generated by the image of a tensor power of the abelianization under iterated commutators. This would make $P$ finite. Hence $P$ has an infinite finitely generated abelian quotient and maps onto $\Z$. In particular, $\Gamma$ is locally indicable.

For a closed surface group of rank $m\ge3$, a primitive integral character onto $\Z$ exists by abelianization. Its kernel is free since the corresponding cover is noncompact. Every infinite index subgroup is free by the same argument. Finite index subgroups $X$ have rank $2+[G:X](m-2)$ by Euler characteristic and mod-two homology. These arguments also apply to the nonorientable surface of genus three.

Every subgroup $X$ of a group in Theorem \ref{introextension} has free kernel $X\cap F$ and quotient isomorphic to a subgroup of $\Gamma$. The quotient is amenable, $X$ is locally indicable, and restriction gives its division rings over all fields. The finitely generated subgroups in our two families have finite classifying spaces by \cite{BK} and surface topology. Limit groups are torsion-free by residual freeness and virtually compact special by \cite[Proposition 6.1]{FM}. A closed hyperbolic surface group is torsion-free because a finite order isometry of the hyperbolic plane fixes a point and deck transformations act freely. An orientable double cover in the nonorientable case reduces virtual compact specialness to the orientable case, since closed orientable surface groups of genus at least two are limit groups. For $k=\Q$ the affiliated-operator division closure is therefore a division ring \cite[Proposition 3.1]{AJ}, identified with $D$ by Hughes uniqueness \cite[\S2.3]{JL}.

For any subgroup $X$, let $\beta(X)=\dim_D H_1(X;D)$, allowing infinite dimensions. This is intrinsic, since extension of scalars gives
$$D\otimes_{D_X}H_i(X;D_X)\simeq H_i(X;D).$$
Indeed $D$ is free as a right $D_X$-module. For $X\ne1$ the augmentation sequence gives
\begin{equation}\label{aug}
0\longrightarrow H_1(X;D)\longrightarrow W_X \longrightarrow D\longrightarrow0.
\end{equation}
The last map is multiplication and is onto since $x-1$ is invertible for $x\ne1$. For $X=1$ both $H_1$ and $W_X$ vanish. For finitely generated $X\ne1$, apply Lemma \ref{vanish} to $X$ and the trivial module.
Since $H_0(X;D)=0$ and $H_i(X;D)=0$ for $i\ge2$, the Euler characteristic of the finite cellular complex with division coefficients is $-\beta(X)$. Thus for all finitely generated $X$, including $X=1$,
\begin{equation}\label{dims}
\beta(X)=b(X),~\dim_D W_X=c(X)\le r(X).
\end{equation}
The inequality follows from generation of the augmentation ideal by generator differences. In particular, $b(X)\le\rr(X)$.

For $k=\Q$ and every $X\le G$, the division ring description of $L^2$-Betti numbers \cite[\S2.3]{JL} gives $b_1^{(2)}(X)=\dim_{D_X} H_1(X;D_X)=\beta(X)$, with infinity allowed. By \cite[Lemma 4.1]{AJ}, $L^2$-independence amounts to injectivity of $H_1(X;D)\to H_1(G;D)$, since a vector space over $D$ has dimension zero exactly when it is zero. Equivalently, the map $W_X\to W_G$ is injective by exact sequence \eqref{aug}, with $X=1$ immediate. This agrees with the formulation in \cite{JKS}, since the ring of affiliated operators $\mathcal U(G)$ is flat as a right $D$-module and $\dim_{\mathcal U(G)}(\mathcal U(G)\otimes_D V)=\dim_D V$ for every left $D$-space $V$, as one sees by choosing a basis.

Let $B=B_G(H)$ be the subgroup supplied by Theorem \ref{orbit}. The identity $e(gh)=e(g)+g e(h)$ and right exactness give
\begin{equation}\label{adjoin}
g\in B \Longleftrightarrow e(g)\in\operatorname{span}_D e(H)  \Longleftrightarrow  \rho_{G,k}(\langle H,g\rangle)=\rho_{G,k}(H).
\end{equation}
The last equivalence uses finite dimensionality of $W_G$. For $1\ne u\in B$ and $vuv^{-1}\in B$ the identity
$$e(vuv^{-1})=(1-vuv^{-1})e(v)+v e(u)$$
puts $e(v)$ in the same span, since the first coefficient is invertible. Thus $B$ is malnormal.

\subsection{Finite-dimensional homology and finite generation}

The following criterion concerns the intrinsic homology of $X$. A finite-dimensional image in the homology of an overgroup would give no such criterion. For example, the kernel of $F(a,b)\to\Z$ sending $a$ to $1$ and $b$ to $0$ has infinite free basis $(a^jba^{-j})_{j\in\Z}$ and maps into a one-dimensional first homology space over the division ring of $F(a,b)$.

\begin{lemma}\label{inc}
Let $Y$ be a limit group, $C$ a maximal abelian subgroup and $V\le Y$ finitely generated. Only finitely many $VyC$ have $V\cap yCy^{-1}\ne1$.
\end{lemma}
\begin{proof}
Maximal abelian subgroups of a limit group are malnormal, and commuting nonidentity elements lie in the same unique maximal abelian subgroup. These facts follow by preserving witnesses to a failure in a free group. Explicitly, commutation is transitive on nonidentity elements, and $[u,yuy^{-1}]=1$ with $u\ne1$ forces $[u,y]=1$, since both assertions hold in free groups.

By Wilton \cite[Theorem B]{Wil} choose $Y_0$ of finite index containing $V$ and a retraction $r_0:Y_0\to V$. Fix a coset $Y_0z$ and put $C_z=zCz^{-1}$. For $y=wz$, $w\in Y_0$, choose $1\ne d\in C_z$ with $wdw^{-1}\in V$. Then $d\in Y_0$ and for $s=r_0(w)^{-1}w$,
$$sds^{-1}=r_0(d)\ne1.$$
All elements $r_0(d)$ obtained in this coset commute since $C_z\cap Y_0$ is abelian. The maximal abelian subgroups $sC_zs^{-1}$ therefore coincide. The normalizer of $C_z$ is $C_z$, so all such $s$ belong to one coset $s_0C_z$. This gives at most one $VyC$ for the fixed $Y_0z$.
\end{proof}

\begin{proposition}\label{finite}
For every subgroup $X$ of a limit group,
$$
\begin{aligned}
  \beta(X)<\infty & \Longleftrightarrow X\mathrm{~is~finitely~generated},\\
  \beta(X)=0 & \Longleftrightarrow  X\mathrm{~is~abelian}.
\end{aligned}
$$
\end{proposition}
\begin{proof}
For the reverse implications, a finitely generated $X$ has finite-dimensional homology by Equation \eqref{dims}. Every abelian subgroup is finitely generated, as verified below. For nontrivial free abelian $X$ of finite rank, the fraction field of $k[X]$ embeds in $D$. Localization is flat and annihilates the trivial module, since $x-1$ becomes invertible for $1\ne x\in X$. Thus all homology with division coefficients vanishes. The trivial group has zero first homology as well.

For the forward implications we use the iterated centralizer extension characterization of Kharlampovich and Miasnikov \cite[Theorem 5.2]{FM}. It suffices to prove both assertions for subgroups of the successive groups of a finite tower starting at a finitely generated free group. By extension of scalars we may use the division ring of the tower group throughout. For a free group the assertions follow from Nielsen--Schreier and exact sequence \eqref{aug}, since the augmentation ideal is free on basis differences.

Consider a step $Y*_C A$ of the tower, where $C$ is a nontrivial maximal abelian subgroup of $Y$ and $A=C\times\Z^m$. By induction $C$ is finitely generated, so $A$ is free abelian of finite rank. To check that every abelian subgroup at this step is finitely generated, first suppose it contains a hyperbolic isometry of the Bass--Serre tree. It acts by translations on the axis, with cyclic image and kernel contained in an edge stabilizer. If instead a nontrivial abelian subgroup consists of elliptic elements, choose a nonidentity element $z$ in it. The subgroup preserves the fixed subtree of $z$. This subtree has diameter at most two, since two distinct edges at a $Y$-vertex have stabilizers with trivial intersection by malnormality of $C$ in $Y$. Its center gives a fixed point, and the assertion follows from the vertex groups.

Now suppose $\beta(X)<\infty$ for a subgroup $X\le Y*_C A$. In the quotient graph of groups for the action of $X$ on the Bass--Serre tree, delete the edges with trivial stabilizer. Choosing a spanning tree after contracting the resulting components expresses $X$ as a free product of their nontrivial fundamental groups and a free group.

Count each free generator as a cyclic factor. For a free product $X=\ast_\lambda X_\lambda$, the universal property of derivations gives
$$I_X\simeq\bigoplus_\lambda R_X\otimes_{R_{X_\lambda}} I_{X_\lambda}.$$
Tensoring preserves this direct sum. Each nontrivial factor contributes at least one dimension by exact sequence \eqref{aug}, while $\dim_D W_X$ is finite. Thus only finitely many factors occur, and each has finite $\beta$.

Consider a component with at least one edge, and denote its fundamental group by $P$. All its vertex and edge groups are nontrivial. Let $\mathcal V$ and $\mathcal E$ index lifts of the vertices and of the unoriented edges to its Bass--Serre tree, one lift per orbit, with one orientation chosen for each edge. Denote the stabilizers by $P_v$ and $P_e$. The cellular sequence of that tree is
$$0\longrightarrow\bigoplus_{e\in\mathcal E}k[P/P_e]\longrightarrow\bigoplus_{v\in\mathcal V}k[P/P_v]\longrightarrow k\longrightarrow0.$$
Apply $\Tor^{k[P]}_*(D,-)$ and Shapiro's lemma. Tensoring with a fixed free resolution of the right $k[P]$-module $D$ commutes with direct sums, and direct sums of modules are exact. Hence the following segment is exact even for an infinite graph.
$$
\begin{aligned}
  \bigoplus_{e\in\mathcal E}H_1(P_e;D)&\longrightarrow
  \bigoplus_{v\in\mathcal V}H_1(P_v;D)\longrightarrow H_1(P;D)\\
  &\longrightarrow\bigoplus_{e\in\mathcal E}H_0(P_e;D)
  \longrightarrow\bigoplus_{v\in\mathcal V}H_0(P_v;D).
\end{aligned}
$$
For each edge, $P_e$ is nontrivial free abelian of finite rank. The localization argument above gives $H_i(P_e;D)=0$ for $i=0,1$. Hence the vertex sum maps isomorphically onto $H_1(P;D)$. Every $Y$-type vertex group is finitely generated by induction and each nonabelian one contributes at least one dimension. There are only finitely many such nonabelian vertices. The $A$-type vertex groups are finitely generated abelian.

At a $Y$-vertex with stabilizer identified with $V\le Y$, incident edges in the component correspond to $VyC$ with $V\cap yCy^{-1}\ne1$. Lemma \ref{inc} gives finite degree. If $V$ is abelian, then $V\le yCy^{-1}$ whenever the intersection is nontrivial, by maximality and transitivity of commutation. Malnormality gives a unique incident edge and its group maps onto $V$. These vertices are leaves contributing no generators or cycles. Removing all such leaves preserves the component group, even for infinitely many leaves, as follows from the graph-of-groups presentation. The remaining edges are incident to the finitely many nonabelian $Y$-vertices and hence are finite in number. The remainder is connected, possibly a single $A$-vertex. The component group is finitely generated. For an isolated vertex, finite generation follows from the induction hypothesis at a $Y$-vertex and from abelianity at an $A$-vertex.

If $\beta(X)=0$ and $X\ne1$, exact sequence \eqref{aug} leaves only one nontrivial free factor. In a component with edges all $Y$-vertices must now be abelian leaves, so its group is an $A$-vertex group. The isolated and cyclic cases also give abelian groups. This completes the induction.
\end{proof}

\begin{proof}[Proof of Theorem \ref{rig}]
Theorem \ref{orbit} gives $\dim_D W_B=\rho_{G,k}(H)\le\dim_D W_G$. Hence $B$ is finitely generated. For limit groups this follows from Proposition \ref{finite} and exact sequence \eqref{aug}. For surface groups, a finite index $B$ is finitely generated, and in the infinite index case $B$ is free with $\dim_D W_B=r(B)$ even in infinite rank. For every finitely generated $K\ge H$ the map $W_H\to W_G$ factors through $W_K$. Thus $\rho_{G,k}(H)\le c(K)$ with equality for $K=B$. At equality the image of $W_K$ in $W_G$ is exactly the span of $e(H)$, giving $K\le B$ by Equation \eqref{adjoin}. In particular, $\rho_{G,k}(H)=c(G)$ holds exactly when $B=G$.

Choose $h_1,\ldots,h_s\in H$ whose vectors form a basis of the image, with $s=\rho_{G,k}(H)$, and put $H_0=\langle h_1,\ldots,h_s\rangle$. The cocycle identity gives $\operatorname{span}_D e(H_0)=\operatorname{span}_D e(H)$, so Equation \eqref{adjoin} gives
$$B_G(H_0)=B_G(H).$$
This equality can hold with $H_0$ strictly smaller than the closure. In $F(a,b)$ the subgroup $\langle a^2\rangle$ has closure $\langle a\rangle$. We can see that $e(a^2)=(1+a)e(a)$ has the same span as $e(a)$, so the closure contains $a$ and has rank one by the minimum formula. The basis element $a$ is not a proper power.
\end{proof}

For $H\ne1$, the naturality of exact sequence \eqref{aug} identifies the homology kernel with $\ker(W_H\to W_G)$, since the map on the rightmost copy of $D$ is the identity. For finitely generated $H$ its dimension is therefore $c(H)-c(B_G(H))=\delta_G(H)$, also when $H=1$. For nontrivial $H$ every finitely generated overgroup $K$ satisfies $c(K)=1+b(K)$. Hence $\delta_G(H)=0$ is equivalent to (2) of Theorem \ref{euler}, and the trivial subgroup satisfies (2) as well. This proves the equivalence of (1) and (2) and shows that injectivity over one field implies injectivity over every field.

We complete Theorem \ref{euler} for limit groups in Section \ref{rest} and for surface groups in Section \ref{restriction}.

\section{Simultaneous restriction in limit groups}\label{rest}

Throughout this section $G$ is a limit group. Its finitely generated subgroups have finitely generated pairwise intersections by Dahmani's theorem \cite[Corollary 0.4]{Dah}.

The restriction argument for a free subgroup of a surface group uses a bound on projective dimension \cite[\S5]{AJ}. Free abelian subgroups of limit groups have no uniform rank bound as the ambient group varies. We use restriction to finite index subgroups and separate a finite collection of double cosets.

\begin{lemma}\label{findex}
Assume $H$ is independent over $D$ in $G$ and $V\le G$ has finite index. Then
$$\bigoplus_{VxH}H_1(V\cap xHx^{-1};D_V)\longrightarrow H_1(V;D_V)$$
is injective.
\end{lemma}
\begin{proof}
Let $M=\ker(k[G/H]\to k)=I_G/I_H^G$. Lemma \ref{vanish} gives $H_2(G;D)=0$. The long exact sequence and Shapiro identify $\Tor_1^R(D,M)$ with the kernel of the map on first homology induced by inclusion. Hence this Tor group vanishes.

The right $R$-module $D_V\otimes_{R_V}R$ maps isomorphically to $D$ by multiplication. For surjectivity first take a finite-index normal core $V_0\le V$. The sum of the spaces $D_{V_0}g$ over $V_0\backslash G$ is a subring, finite dimensional on the left over $D_{V_0}$. Right multiplication by a nonzero element is injective and hence surjective. This subring is a division ring containing $R$ and equals $D$. For any $V$, injectivity follows from the Linnell property \cite[Theorem 2.5]{JL}. In fact the source is a direct sum of copies of $D_V$ indexed by $Vg\in V\backslash G$, and the representatives are left independent over $D_V$. If $P_\bullet\to M$ is an $R$-free resolution, its restriction is $R_V$-free and
$$D_V\otimes_{R_V}P_\bullet\simeq (D_V\otimes_{R_V}R)\otimes_R P_\bullet\simeq D\otimes_R P_\bullet.$$
Thus $\Tor_1^{R_V}(D_V,M)=0$. As a left $R_V$-module, $k[G/H]$ is the sum of the permutation modules of the indicated orbits. The restricted augmentation sequence gives the claimed injection by Shapiro. For the orbit of $xH$, the identification $V/(V\cap xHx^{-1})\to VxH/H$ sends the identity coset to $xH$, so the map to $H_1(V;D_V)$ is induced by inclusion of the stabilizer.
\end{proof}

\begin{proof}[Theorem \ref{euler} for limit groups]
Assume (1) and fix a field $k$. The defect formula gives independence over $D$. Fix a finitely generated $U\le G$ and any finite list of distinct $Ux_iH$. Set $Y_i=x_iHx_i^{-1}$ and $J_i=U\cap Y_i$. By the $L^2$-Hall theorem for limit groups \cite[Theorem B]{FM}, each finitely generated $J_i$ is independent in some finite index subgroup $A_i$ of $Y_i$ containing $J_i$. Apply the field comparison already proved to $J_i\le A_i$. Then independence holds with our chosen coefficients.

We choose a finite index $V\ge U$ such that the $Vx_iH$ are distinct and $V\cap Y_i\le A_i$. Limit groups have separable double cosets \cite[Proposition 6.1]{FM}. Separate $x_j$ from $Ux_iH$ for $j\ne i$ in finite quotients. Write $Y_i\setminus A_i$ as a finite union of right cosets $A_i y$. Each misses $U$, so $1\notin UA_i y$. Separate $1$ from each such product, using finite generation of $U$ and $A_i$. For the joint quotient $q$ take $V=q^{-1}(q(U))$. An equality $Vx_iH=Vx_jH$ would give $q(x_j)\in q(Ux_iH)$, and an element of $V\cap(A_i y)$ would give $1\in q(UA_i y)$. These are exactly the coincidences excluded in the finite quotients.

Set $J'_i=V\cap Y_i$. The injection on $H_1$ from $J_i$ to $A_i$ factors through $J'_i$, so $J_i\to J'_i$ gives an injection as well. Throughout we may extend the division coefficients to $D$, which preserves and reflects injectivity. The composite
$$\bigoplus_i H_1(J_i;D)\longrightarrow\bigoplus_i H_1(J'_i;D)\longrightarrow H_1(V;D)$$
is injective by Lemma \ref{findex}. By functoriality this composite is also the sum of the maps from the $J_i$ to $U$ followed by the map $H_1(U;D)\to H_1(V;D)$. Its injectivity forces the sum into $H_1(U;D)$ to be injective. Every vector in a direct sum has finite support. Since $D$ is faithfully flat over $D_U$, this proves (5). Taking dimensions and using Equation \eqref{dims} gives (4). Its identity summand gives (3), and taking $U=K\ge H$ gives (2).
\end{proof}

\section{Surface groups and the rank threshold}\label{modules}
In Sections \ref{modules}--\ref{action}, let $G=\pi_1(S)$ with $S$ closed and connected, $\chi(S)<0$ and $m=r(G)$. The additive dimension identities below allow arbitrary subgroups, including those of infinite rank.

For a left $R_X$-module $N$, set $\beta_i^X(N)=\dim_{D_X}\Tor_i^{R_X}(D_X,N)$. We abbreviate $\rho_{G,k}$ to $\rho_k$ and recall that $M_G=I_G/I_H^G$.

\begin{lemma}\label{kernels}
For all $X\le G$, $H_2(X;D)=0$. The dimension of $W_X$ equals $r(X)$ for free $X$ (including infinite rank) and $r(X)-1$ for finite index $X$. Moreover, for every subgroup $H\le G$,
$$
\begin{aligned}
  \Tor_1^R(D,M_G)&\simeq\ker(W_H\to W_G)\\
  &\simeq\ker\big(H_1(H;D)\to H_1(G;D)\big),\\
  \dim_D W_H&=\rho_k(H)+\beta_1^G(M_G),\\
  \rho_k(H)&=m-1-\beta_0^G(M_G)\le \min\{\mu_G(H),m-1\}.
\end{aligned}
$$
\end{lemma}
\begin{proof}
Free groups have free augmentation ideal on the basis differences. In a closed surface presentation the single Fox row has a nonzero coordinate. For a first commutator $aba^{-1}b^{-1}$ use $1-aba^{-1}$, and for a first square $a^2$ use $1+a$. Both survive in characteristic two. Asphericity and the cellular resolution give the asserted vanishing and dimension. Since $R$ is right free over $R_H$, multiplication identifies $R\otimes_{R_H}I_H$ with $I_H^G$. Apply the Tor sequences to
$$0\to I_H^G\to I_G\to M_G\to0,~0\to M_G\to k[G/H]\to k\to0.$$
In the first sequence $\Tor_1^R(D,I_G)=H_2(G;D)=0$. In the second, the term preceding $\Tor_1^R(D,M_G)$ is $H_2(G;D)=0$, and Shapiro identifies the map on degree-one homology with the map induced by inclusion. Factoring the map through $W_L$ for a minimum-rank overgroup $L$ proves the bound. This includes $H=1$.
\end{proof}

\begin{proof}[Proof of the rank formula in Theorem \ref{inertia}]
If $[G:K]<\infty$, then
$$c(K)=1+[G:K](m-2)\ge m-1,$$
with equality at $G$. Every finitely generated infinite index overgroup has $c(K)=r(K)$. Thus $c(K)\ge\min\{\mu_G(H),m-1\}$ for every finitely generated overgroup. If $\mu_G(H)<m-1$, every overgroup of minimum rank has infinite index and realizes this bound. Theorem \ref{rig} identifies $B_G(H)$ with the largest such overgroup. If $\mu_G(H)\ge m-1$, then $G$ itself attains the bound and $B_G(H)=G$.
\end{proof}

\paragraph{Comparison with earlier rigidity results.}
For finitely generated $H$, formula \eqref{surfaceformula} over $\Q$ and $\F_2$ also follows from \cite[\S7.2]{JKS}. In the rational case the inclusion $D\hookrightarrow\mathcal U(G)$ into the ring of affiliated operators splits as a map of right $D$-spaces. Thus tensoring a left $R$-module with $D$ or $\mathcal U(G)$ gives the same torsion kernel. For either field, the closure $B$ in \cite{JKS} is finitely generated by their Corollary 7.6. Their Proposition 6.5 and Lemmas 7.3--7.4 give $W_H\twoheadrightarrow W_B\hookrightarrow W_G$ by the two sequences at the end of the proof of Theorem \ref{orbit}. By Lemma \ref{kernels}, $B$ cannot have proper finite index. If $B$ is free, then $\rho_k(H)=r(B)$ and $\rho_k(H)\le\mu_G(H)\le r(B)$. If $B=G$, then $\rho_k(H)=m-1\le\mu_G(H)$.

\begin{corollary}\label{defect}
For every finitely generated $H\le G$ and every field,
$$\beta_0^G(M_G)=\max\{0,m-1-\mu_G(H)\},~\beta_1^G(M_G)=\dim_D W_H-\min\{\mu_G(H),m-1\}.$$
In particular, the injectivity of $H_1(H;D)\to H_1(G;D)$ is independent of the field.
\end{corollary}
\begin{proof}
Combine Lemma \ref{kernels} with formula \eqref{surfaceformula}.
\end{proof}

\begin{corollary}\label{algorithm}
Given words for a finite generating tuple of $H$ in a standard closed surface presentation, one can compute $\rho_{G,k}(H)$ over all fields by a single minimum-overgroup-rank computation in an explicitly based free group of finite rank. Membership in $B_G(H)$ is decidable.
\end{corollary}
\begin{proof}
Here $G$ is a closed surface group as above, $m=r(G)$, and the input tuple may have any finite length. For a primitive integral character the relator has division rank one by Lemma \ref{kernels}. Every Fox term is supported on a prefix, including the prefix ending at an inverse letter for its negative contribution. We may use all prefix heights, even where cancellation occurs. For input and relator lengths at most $L_*$ their width is at most $2L_*\max_x|\pi(x)|$.

Use the presentation and character
$$G=\langle t,a,z_1,\ldots,z_{m-2}\mid tat^{-1}a^{-\epsilon}R(z)=1\rangle,~\pi(t)=1,~\pi(a)=\pi(z_j)=0.$$
In the orientable case take the first commutator $[t,a]$, $\epsilon=1$, and the remaining commutators for $R$. In the nonorientable presentation $x_1^2 x_2^2 R=1$, put $t=x_1$, $a=x_1 x_2$, so $x_2=t^{-1}a$ and $\epsilon=-1$. This works also in genus three. Rewrite all input words in these generators. Let $\ell\le0\le r$ be the least and greatest prefix heights among the rewritten words and relator, including the empty prefixes. Put $w=r-\ell$ and $n=mw+1$. Choose the section $s_j=t^j$ and let $y_0=1$ in additive notation for the quotient. We use Proposition \ref{finitewin} with $h=m$ and $K=[\ell,r]\cap\Z$.

Set $a_j=t^jat^{-j}$ and $z_{\nu,j}=t^jz_\nu t^{-j}$, and let $R_j=R(z_{1,j},\ldots,z_{m-2,j})$. Schreier rewriting with transversal $(t^j)_{j\in\Z}$ presents $F=\ker\pi$ on these letters, with exactly the relations
$$a_{j+1}=R_j^{-1}a_j^\epsilon,~a_j=(R_j a_{j+1})^\epsilon~(j\in\Z),$$
where the second formula is the first solved backwards. Consequently
$$\{a_0\}\cup\{z_{\nu,j}:1\le\nu\le m-2,\ j\in\Z\}$$
is a free basis. In the free group on this set define every $a_j$ by the two recursions starting at zero. This gives an inverse to the map onto the Schreier presentation.

For $0\le q<n$ scan $h_i$ starting at height $q$. A letter $t^{\pm1}$ changes the height by $\pm1$ and emits no letter. Each other letter emits its indexed copy at the current height with its original sign. The resulting word represents $t^q h_i t^{-q-\pi(h_i)}=f_{q,i}$, as is seen by multiplying the indexed letters and cancelling consecutive powers of $t$. Substitute recursively for $a_j$ and form the words $y_q^{-1}f_{q,i}y_{q+\pi(h_i)}$ for $\Omega=\{0,\ldots,n-1\}$.
The indices used, including those of $y_q$ and $y_{q+\pi(h_i)}$ in $J_\Omega$, all lie in
$$I=[\ell,n-1+r]\cap\Z,~|I|=n+w.$$
This interval contains zero and every intermediate height in the recursions. The free factor of $U$ on $a_0$, the $z_{\nu,j}$ for $j\in I$ and the $y_j$ for $0\ne j\in I$ has rank $(m-1)(n+w)$. Retraction to this factor fixes $J_\Omega$ and cannot increase generator rank, so the minimum is unchanged.

Fold the based loops for the resulting tuple to form its Stallings core. Enumerate its principal quotients by vertex partitions and folding, retaining folded based cores \cite[Theorems 11.2 and 11.3]{KM}. Every such quotient represents an overgroup. Conversely, the based map into the core of a finitely generated overgroup has image a connected subgraph. Its fundamental group is a free factor of the overgroup by extending a spanning tree. Thus some principal quotient realizes the minimum. Taking the least value of $1+\#\mathrm{edges}-\#\mathrm{vertices}$, with unoriented edges, gives $u_n$. The answer is $\lfloor u_n/n\rfloor=\min\{\mu_G(H),m-1\}$, since $n>mw$. Apply the same procedure after adjoining a test word and compare the two ranks to decide closure membership.
\end{proof}

\paragraph{A negative starting height.}
In the nonorientable genus-three presentation put $z=z_1$, $R=z^2$ and $h=x_2=t^{-1}a$. The input and relator together give $[\ell,r]=[-1,1]$, so $w=2$ and $n=7$. The seven words are
$$y_q^{-1}a_{q-1}y_{q-1}~(0\le q<7),~a_{-1}=a_0^{-1}z_{1,-1}^{-2}.$$
Here $z_{1,j}=t^jzt^{-j}$. Killing the kernel letters and abelianizing gives the successive differences of the $y$-coordinates along the path from $-1$ to $6$, with $y_0=1$. They form a basis of $\Z^7$, since each vertex coordinate is the signed sum along its path from zero. Every overgroup therefore needs at least seven generators. The displayed words give $u_7=7$ and the algorithm returns $1$.

\begin{example}[Two subgroups with rank four]\label{genus}
In $G=\langle a,b,c,d\mid [a,b][c,d]=1\rangle$, let $H_+=\langle a^3,b,c,d\rangle$. Its image in mod-two abelianization has dimension four, so $r(H_+)=\mu_G(H_+)=4$. The first coordinate modulo three proves properness. The index formula now shows that $H_+$ is free. For the kernel $U$ of the first coordinate modulo two, Schreier's formula gives
$$r(H_+\cap U)=1+2(4-1)=7>6=r(U).$$
Put $(x,y,z)=(a,b,c)$. Since $dcd^{-1}=[a,b]c$, the free vertex $F=\langle x,y,z\rangle$ is obtained by cutting along a nonseparating two-sided curve. Put $H_-=\langle x^2,y,xyx^{-1},z\rangle$. The first three generators form a Schreier basis of an index-two subgroup of $\langle x,y\rangle$, so $r(H_-)=4$. Proposition \ref{cut} below gives $\mu_G(H_-)=3$. By formula \eqref{surfaceformula} both subgroups have augmentation image rank $3$ over every field.
\end{example}

\section{Surface restriction, cuts and inertia}\label{restriction}

\begin{proposition}\label{strong}
For a proper subgroup $H$ of rank at most $m-1$, compression, inertia, strong inertia and $L^2$-independence are equivalent. Under these conditions, for each finitely generated $U\le G$,
$$\mathcal S_G(U,H)\le\max\{0,-\chi(U)\}.$$
\end{proposition}
\begin{proof}
The subgroup $H$ is free and $\mu_G(H)\le r(H)\le m-1$. By formula \eqref{surfaceformula} and Lemma \ref{kernels}, the kernel of $W_H\to W_G$ has dimension $r(H)-\mu_G(H)$. Thus compression is equivalent to independence over any field.

Suppose $H$ is independent and fix $k$. We use the projective dimension argument of \cite[Propositions 5.1--5.2]{AJ} and the full permutation module as in \cite[Proposition 2.10]{J}. Lemma \ref{kernels} gives $\Tor_1^R(D,M_G)=0$. The cellular resolution gives $\pd_R I_G\le1$, and $I_H^G$ is free, so $\pd_R M_G\le1$. For any finitely generated $U\le G$, multiplication embeds the right $R$-module
$$P_U=D_U\otimes_{R_U}R\hookrightarrow D$$
by the Linnell property \cite[Theorem 2.5]{JL}. The long exact sequence in the first variable gives
$$0=\Tor_2^R(D/P_U,M_G)\longrightarrow\Tor_1^R(P_U,M_G)\longrightarrow\Tor_1^R(D,M_G)=0.$$
Consequently $\Tor_1^{R_U}(D_U,\res_U^G M_G)=0$ by Shapiro. Restrict the entire second sequence of Lemma \ref{kernels}. With $J_x=U\cap xHx^{-1}$ one obtains
$$\res_U^G k[G/H]=\bigoplus_{UxH}k[U/J_x],~\bigoplus_{UxH}H_1(J_x;D_U)\hookrightarrow H_1(U;D_U).$$
The direct sum is obtained by Shapiro on each orbit. Tensoring a fixed right resolution commutes with direct sums, so there is no finiteness assumption on the double coset set. Here each $J_x$ is free. A nontrivial free group of rank $s$ has first homology of dimension $s-1$ for these coefficients since one boundary coordinate is invertible. The dimension is infinite for infinite rank and zero for the trivial group. Thus all $J_x$ are finitely generated. The target has dimension $\rr(U)$ for free $U$ and $r(U)-2$ for finite index $U$, by the augmentation sequence. Taking dimensions gives $\mathcal S_G(U,H)\le b(U)\le\rr(U)$, proving strong inertia and the asserted bound. Conversely, the identity double coset gives ordinary inertia (with $U=1$ immediate), and testing on overgroups gives compression.
\end{proof}

\begin{proof}[Completion of Theorem \ref{euler} for surface groups]
For $H=G$ the only orbit gives the identity. A proper independent $H$ is free of rank at most $m-1$ by Lemma \ref{kernels} and the dimension bound. The proof of Proposition \ref{strong} gives (5) over every field. Taking dimensions gives (4), whose identity summand gives (3). Taking $U\ge H$ gives (2).
\end{proof}

\begin{proposition}\label{cut}
Suppose that cutting the surface gives a free vertex group $F$ of rank $m-1$ and a presentation $G=\langle F,t\mid ta=bt\rangle$ or $G=\langle F,t\mid t^2=a\rangle$, with the indicated boundary elements nontrivial in $F$. For any field, $W_F\to W_G$ is an isomorphism. For a free basis $x_1,\ldots,x_{m-1}$ put $A_i=I_{\langle x_1,\ldots,x_i\rangle}^G$, $A_0=0$. Each map
$$D\otimes_R(A_i/A_{i-1})\longrightarrow D\otimes_R(I_G/A_{i-1})$$
is injective. For every finitely generated $H\le F$, $\mu_G(H)=\mu_F(H)$ and the four properties in Proposition \ref{strong} are equivalent.
\end{proposition}
\begin{proof}
The cocycle identity $e(uv)=e(u)+u e(v)$ applied to the two relations gives, respectively,
$$e(t)=(1-b)^{-1}\big(e(b)-t e(a)\big),~e(t)=(1+t)^{-1}e(a).$$
Both inverses act on the left and exist even in characteristic two. Thus $W_F$ maps onto $W_G$ and the dimensions agree. The $e(x_i)$ form a basis. Since $R$ is free on the right over $R_F$, the free basis of $I_F$ gives $A_i=\bigoplus_{j\le i}R(x_j-1)$.
In particular, $A_i/A_{i-1}$ is free of rank one, so the source is one-dimensional. The image generator is $e(x_i)$ modulo the span of its predecessors by right exactness, so it is nonzero. The target dimension is $m-i$.

For finitely generated $H\le F$, Corollary \ref{freeinput} gives image rank $\mu_F(H)$ in $W_F$ after extending scalars from $D_F$ to $D$. Since $W_F\to W_G$ is an isomorphism and $\mu_G(H)\le r(F)=m-1$, formula \eqref{surfaceformula} gives $\mu_G(H)=\mu_F(H)$. For $r(H)\le m-1$ apply Proposition \ref{strong}. If $r(H)>m-1$, the overgroup $F$ rules out compression and hence both forms of inertia, while $\dim_D W_H> \dim_D W_G$ rules out independence. In Example \ref{genus}, the vectors $e(x^2)=(1+x)e(x)$, $e(y)$ and $e(z)$ span $W_G$. Thus $\mu_G(H_-)=3$.
\end{proof}

\section{Normal chains in surface groups}\label{action}

\begin{lemma}\label{rat}
The group $G$ admits a faithful representation in $\operatorname{PGL}_2(\Q)$.

\end{lemma}
\begin{proof}
It suffices to treat the nonorientable surface of genus three, with group
$$G_3=\langle a,b,t\mid [a,b]=t^2\rangle.$$
Its orientation double cover has genus two, which has cyclic covers of every positive degree. For the nonorientable surface of genus $m\ge3$, take the kernel of the map $G_3\to\Z/(m-2)$ sending $a$ to $1$ and $b,t$ to $0$. It contains the orientation-reversing $t$, and the Euler characteristic gives genus $m$.

Start with a closed hyperbolic metric on the surface of genus three. Cutting along a one-sided geodesic with orientable complement gives a one-holed torus. Take two simple geodesic generators meeting once in this torus, based at their intersection. Their commutator is a boundary loop up to conjugation and inversion, so we can choose the based one-sided element $t$ as in the presentation. In the real projective holonomy take determinant-one lifts $A,B$ of the first two generators and a determinant-minus-one lift $T$ of $t$. Put $C=[A,B]$. The axes intersect at angle $\alpha$ and their translation lengths are $l_a,l_b$. Then
$$\operatorname{tr} C=2-4\sinh^2(l_a/2)\sinh^2(l_b/2)\sin^2\alpha<2.$$
This follows by putting $A$ in diagonal form with eigenvalues $\exp(\pm l_a/2)$ and conjugating the analogous diagonal form of $B$ by a rotation matrix of angle $\alpha/2$. Signs of lifts do not affect the commutator. Since the boundary is hyperbolic, $\operatorname{tr} C<-2$. Projective equality gives $C=\pm T^2$, and $\operatorname{tr}(T^2)=(\operatorname{tr}T)^2+2$ forces $C=-T^2$. Thus $I+C=-(\operatorname{tr}T)T$ represents $t$.

For any sufficiently close real invertible $A',B'$ take $C'=[A',B']$ and $T'=(I+C')/2$. Cayley--Hamilton gives
$$(T')^2=\tfrac14(2+\operatorname{tr} C')C' .$$
The scalar is nonzero. This yields nearby projective representations. We recall why all sufficiently close representations here are faithful. Lift a finite geodesic triangulation of the original surface. Keep one image vertex per orbit fixed and extend equivariantly for the new representation. Replace edges by geodesic segments and faces by their geodesic triangles. For the finitely many orbit representatives of faces and vertex stars, nondegeneracy, the cyclic order of rays and the choice of the consecutive sectors persist under small perturbations. Neighboring triangles remain on opposite sides of their common edge. Thus the triangles define a local isometry to the hyperbolic plane for the resulting glued metric, including at vertices where the sectors fill one turn. This metric descends to a compact surface, so its lift is complete. The local isometry is a covering of the simply connected hyperbolic plane and hence an isometry. Equivariance implies faithfulness.

By density choose rational matrices $A',B'$ in this neighborhood. The formula for $T'$ then gives an invertible rational matrix. Restriction gives the required faithful representation of $G$. Appendix \ref{padic} records a refinement with congruence conditions.
\end{proof}

\begin{lemma}\label{projective}
If $p>5$ is prime and $J\le\operatorname{PGL}_2(\F_p)$ has $J''\ne1$ and $|J|>60$, then $J$ contains $\PSL_2(\F_p)$.
\end{lemma}
\begin{proof}

If $p\nmid|J|$, each nonidentity element fixes exactly two points over the algebraic closure. A point stabilizer is cyclic, since its affine translation kernel is a $p$-group and finite multiplicative subgroups are cyclic. Let $s_i$ be the stabilizer orders on the $b$ orbits with nontrivial stabilizers. Counting pairs of a nonidentity element and a fixed point gives
$$\sum_{i=1}^b(1-1/s_i)=2-2/|J|.$$
Hence $b=2$ or $3$. For two orbits both $s_i=|J|$, giving a cyclic group. For three orbits order the $s_i$ increasingly. Then $\sum_i1/s_i>1$ forces $s_1=2$. If $s_2=2$ the group has a cyclic subgroup of index two and $J''=1$. Otherwise $s_2=3$ and $s_3=3,4,5$ give orders $12,24,60$. Each possibility is excluded.

Thus $J$ contains an element of order $p$ and hence the full translation subgroup fixing its unique rational fixed point in suitable coordinates, since the field is prime. The whole group cannot fix that point, since a point stabilizer is metabelian. Conjugating within $J$ provides the full unipotent group at a second point. In coordinates putting these points at infinity and zero, the two elementary unipotent groups generate $\PSL_2(\F_p)$. Conjugation by a projective change of coordinates preserves this subgroup.

\end{proof}

The next lemma gives the normal chains for both Theorems \ref{inertia} and \ref{rank}.

\begin{lemma}\label{chaincriterion}
Let $L$ be a finitely generated group and $H\le L$. Suppose that for every finite subset $P\subseteq L\setminus\{1\}$ there is a homomorphism $\varphi:L\to\operatorname{PGL}_2(\Q)$ such that $1\notin\varphi(P)$ and $\varphi(H)$ is nonabelian free. Then there is a strictly descending chain of finite-index normal subgroups $N_i\trianglelefteq L$ with $\bigcap_i N_i=1$ and $HN_i=L$ for every $i$.
\end{lemma}
\begin{proof}
Fix $P$ and choose $\varphi$ as above. We first construct, for arbitrarily large primes $p$, a homomorphism $q:L\to\PSL_2(\F_p)$ with $1\notin q(P)$ and $q(H)=\PSL_2(\F_p)$.

Let $\Z_{(p)}$ be the rationals with denominator prime to $p$. Choose rational matrix representatives $A_1,\ldots,A_s$ for the images of a finite generating set of $L$. Write $\det A_j=d_j u_j^2$ with $d_j$ a signed squarefree integer and $u_j\in\Q^\times$. Let $S$ be the set of odd primes dividing some $d_j$ and put $M=8\prod_{\ell\in S}\ell$. By Dirichlet's theorem there are infinitely many primes $p\equiv1\pmod M$. For such primes $-1$ and $2$ are squares modulo $p$, and quadratic reciprocity gives
$$\left(\frac{\ell}{p}\right)=\left(\frac{p}{\ell}\right)=1~(\ell\in S).$$
Excluding the finitely many primes at which some $A_j$ fails to lie in $\GL_2(\Z_{(p)})$, we may reduce $\varphi$ projectively modulo $p$. Indeed, every word in the $A_j^{\pm1}$ representing the identity projectively is a scalar matrix with scalar a unit in $\Z_{(p)}$. All the determinants are squares modulo $p$, so the resulting map $q$ takes values in $\PSL_2(\F_p)$.

Since $\varphi(H)$ is nonabelian free, choose $w\in H''$ and $h\in H$ such that $\varphi(w)\ne1$ and $\varphi(h)\ne1$. Then $\varphi(h^{60!})\ne1$ as well. Each element of $P\cup\{w,h^{60!}\}$ has a nonscalar image under $\varphi$, and a nonzero off-diagonal entry or difference of diagonal entries stays nonzero outside a finite set of primes. For the remaining primes $p>5$, the group $J=q(H)$ satisfies $J''\ne1$ and $|J|>60$. Lemma \ref{projective} now gives $J=\PSL_2(\F_p)$.

Enumerate $L\setminus\{1\}$ and take its successive finite initial segments as $P$. This gives maps $q_i:L\to S_i=\PSL_2(\F_{p_i})$ with strictly increasing primes $p_i>5$. The image of $H$ in every product $\prod_{j=1}^i S_j$ is the full product. Indeed, by induction it projects onto both $\prod_{j<i}S_j$ and $S_i$. By Goursat's lemma a proper subdirect product would give a surjection $\prod_{j<i}S_j\to S_i$, since $S_i$ is simple. The image of each earlier factor would be normal in $S_i$ and of smaller order, hence trivial.

Set $N_i=\bigcap_{j=1}^i\ker q_j$. Surjectivity on $H$ gives $HN_i=L$ and $[L:N_i]=\prod_{j=1}^i |S_j|$, so the chain is strictly descending. The choice of the initial segments gives $\bigcap_i N_i=1$.
\end{proof}

\begin{proof}[Completion of the proof of Theorem \ref{inertia}]
Let $H$ be a proper subgroup of rank $m$. By the surface index formula, $H$ has infinite index, so it is free and nonabelian. The faithful representation of Lemma \ref{rat} satisfies the hypothesis of Lemma \ref{chaincriterion} for $L=G$ and every finite set $P$. We obtain a strictly descending chain $N_i\trianglelefteq G$ of finite index with $\bigcap_iN_i=1$ and $HN_i=G$. Put $d_i=[G:N_i]$. Then $[H:H\cap N_i]=d_i$, so Schreier's formula and the surface index formula give
$$r(H\cap N_i)-r(N_i)=1+d_i(m-1)-\big(2+d_i(m-2)\big)=d_i-1.$$
Since $d_i\to\infty$, inertia fails at rank $m$, and independence fails by dimension.
If $r(H)>m$, the overgroup $G$ rules out compression. In this case $\dim_D W_H>m-1$ by Lemma \ref{kernels}, so independence fails as well. For $H=G$ all four conditions hold. Proposition \ref{strong} covers the remaining ranks.
\end{proof}

\begin{corollary}\label{fixed}
Let $G=\pi_1(S)$ for a connected closed surface $S$ with $\chi(S)<0$. For any family $\mathcal B$ of endomorphisms of $G$, the fixed subgroup $H=\operatorname{Fix}(\mathcal B)$ is strongly inert. For every field $k$ the inclusion induces an injection $H_1(H;D)\to H_1(G;D)$.
\end{corollary}
\begin{proof}
If every member of $\mathcal B$ is the identity, then $H=G$. Otherwise $r(H)<r(G)$ by \cite[Theorem 1.3]{WZ14}, and $H$ is compressed by \cite[Corollary 3.7]{ZVW15}. Theorem \ref{inertia} gives strong inertia and $L^2$-independence. The defect formula of Theorem \ref{euler} gives the injection over each field.
\end{proof}

\section{Normal chains and ordinary inertia}\label{normal}

We return to limit groups for the next two sections.

\begin{lemma}\label{simple}
Let $L$ be a limit group and $H\le L$ nonabelian. There is a descending chain of finite-index normal subgroups $N_i\trianglelefteq L$ with $\bigcap_i N_i=1$ and $HN_i=L$ for every $i$.
\end{lemma}
\begin{proof}
Fix a finite set $P\subseteq L\setminus\{1\}$ and a nontrivial commutator $[x,y]$ with $x,y\in H$. By full residual freeness there is a homomorphism from $L$ to a free group whose kernel misses $P\cup\{[x,y]\}$. Its image is finitely generated and free, so it embeds in $\PSL_2(\Z)$, for instance in the free subgroup of rank two given by the kernel of reduction modulo two. The composite $L\to\PSL_2(\Z)\le\operatorname{PGL}_2(\Q)$ maps $H$ onto a nonabelian free group. Lemma \ref{chaincriterion} gives the required chain.
\end{proof}

\begin{proof}[Proof of Theorem \ref{rank}]
For $U\ne1$ the identity double coset shows that strong inertia implies inertia. The case $U=1$ is immediate. Testing inertia on overgroups gives compression.

Suppose $H$ is nonabelian and put $B=B_G(H)$. By Theorem \ref{rig}, $B$ is a finitely generated subgroup of a limit group and hence a limit group. Apply Lemma \ref{simple} to $H\le B$. Since $HN_i=B$, the indices $[H:H\cap N_i]$ and $[B:N_i]$ agree. The subgroups $H\cap N_i$ form an exhausting normal chain in $H$. Applying \cite[Theorem A(1)]{BK} to both chains gives
$$\lim_i \frac{r(H\cap N_i)-r(N_i)}{[B:N_i]}=-\chi(H)+\chi(B)=\delta_G(H).$$
Positive defect therefore gives unbounded excess, witnessed by finitely generated subgroups of $G$. They have finite index in $B$, which may have infinite index in $G$. For abelian $H$ independence follows from $b(H)=0$. This proves that inertia implies independence.

If $H$ is free and independent, each $J_x$ is free. For every finitely generated $U\le G$, Theorem \ref{euler} gives
$$\sum_{UxH}\rr(J_x)=\sum_{UxH} b(J_x)\le b(U)\le\rr(U).$$
Thus $H$ is strongly inert. For free ambient groups this implication is due to Jaikin-Zapirain \cite[Proposition 2.10]{J}.
\end{proof}

\begin{corollary}\label{vertex}
If $F\le G$ is finitely generated free and independent, compression, inertia, strong inertia and $L^2$-independence are equivalent for every finitely generated $H\le F$. Moreover $\min_{H\le K\le G}r(K)=\min_{H\le K\le F}r(K)$.
\end{corollary}
\begin{proof}
By exact sequence \eqref{aug} the map $W_F\to W_G$ is injective. Thus $\rho_{G,k}(H)=\rho_{F,k}(H)$, using scalar extension. By Theorem \ref{rig} the latter is the right minimum since every subgroup of $F$ is free. The left minimum lies between this common image rank and the right minimum. Thus compression gives $\rho_{G,k}(H)=r(H)=c(H)$, hence independence. The other implications follow from Theorem \ref{rank}. For example, the initial free group of a tower of centralizer extensions is independent, by the tree homology sequence at each step.
\end{proof}

\section{Six patterns in one group}\label{examples}

Take $A=\langle a,b\mid[a,b]=1\rangle$, $G=A*\langle t\rangle$ and $C=\langle a^2,b\rangle$. This $G$ is a centralizer extension of the free group on $a,t$. It has $r(G)=3$, $c(G)=2$. The last four columns denote compression, inertia, strong inertia and $L^2$-independence, in that order. We use $+$ for true and $-$ for false.
\begin{center}
\begin{tabular}{@{}lcccccc@{}}
  \toprule
  $H$ & $r(H)$ & $c(H)$ & C & I & S & $L^2$\\
  \midrule
  $A$ & 2&1&$+$&$+$&$+$&$+$\\
  $C$ & 2&1&$+$&$+$&$-$&$+$\\
  $\langle C,t\rangle$ & 3&2&$+$&$-$&$-$&$+$\\
  $\langle A,tAt^{-1}\rangle$ & 4&2&$-$&$-$&$-$&$+$\\
  $\langle a,t,btb\rangle$ & 3&3&$+$&$-$&$-$&$-$\\
  $\ker(G\to\Z/2,\ a\mapsto1,\ b,t\mapsto0)$ & 4&3&$-$&$-$&$-$&$-$\\
  \bottomrule
\end{tabular}
\end{center}

\paragraph{The two lattices.}
By Kurosh the nontrivial $U\cap xAx^{-1}$ over $U\backslash G/A$ occur as free factors in $U$. The sum of their reduced ranks is at most $\rr(U)$ by Grushko. Thus $A$ is strongly inert. Since $r(C\cap U)\le r(A\cap U)$, $C$ is inert. Taking $U=C$, the cosets represented by $1,a$ give two copies of $C$ and violate strong inertia. Both lattices have zero first division homology. In particular, $\rho_{G,k}(A)=1$ whereas $\min\{\mu_G(A),r(G)-1\}=2$, where $\mu_G$ is the minimum generator rank of an overgroup. The subgroup $\langle a,t\rangle$ also has minimum generator rank two but its image rank is two by Corollary \ref{vertex}.

\paragraph{Compression and independence together.}
Let $H=\langle C,t\rangle=C*\langle t\rangle$. The inclusion induces a surjection
$$H_1(H;\Q)\longrightarrow H_1(G;\Q)$$
because $2[a],[b],[t]$ span the target. It factors through the rational homology of every overgroup, so each overgroup has rank at least three. Thus $H$ is compressed. By the free product decomposition, $e(a),e(t)$ form a basis of $W_G$. Since $e(a^2)=(1+a)e(a)$ and $1+a$ is nonzero even in characteristic two, $\rho_{G,k}(H)=2=c(H)$.

Take $s=ta$ and $U=\langle C,s\rangle$. Fixing $A$ and replacing $t$ by $ta$ is an automorphism, so $r(U)=3$.
We claim
$$H\cap U=C*tCt^{-1},~r(H\cap U)=4.$$
Write an element of $U$ in reduced form
$$c_0s^{\epsilon_1}c_1\cdots s^{\epsilon_n}c_n,~\epsilon_i=\pm1,~c_i\in C,$$
where $c_i\ne1$ between opposite signs. For $n>0$ expand $s=ta$.
The intervening $A$-syllables for sign pairs $++,+-,-+,--$ are respectively $ac_i,c_i,c_i,c_i a^{-1}$. None is trivial. Membership in $H$ requires every $A$-syllable to be in $C$. Thus the signs alternate. An initial minus sign gives $c_0a^{-1}\notin C$, and a final plus sign gives $ac_n\notin C$. Hence the signs begin with $+$ and end with $-$. The word is built from $C$ and $sCs^{-1}=tCt^{-1}$. The reverse inclusion and free product assertion follow by normal form.

For the same $H$ the excess is unbounded even among normal finite index test groups in $G$. For $n\ge1$ let $V_n$ be the kernel of the surjection
$$G\longrightarrow\Z/(2n),~a\longmapsto n,~b\longmapsto0,~t\longmapsto1.$$
In the splitting of $G$ with vertex group $A$ and a single loop of trivial edge group, the quotient graph for $V_n$ has $n$ vertices with group $C$ and $2n$ edges. We can see that the image of $A$ has order two. The graph is connected, so $V_n\cong(\ast_{j=1}^{n}C)*F_{n+1}$. In the corresponding splitting of $H=C*\langle t\rangle$, the image of $H$ is still all of $\Z/(2n)$ but the image of $C$ is trivial. The quotient graph for $H\cap V_n$ has $2n$ vertices with group $C$ and $2n$ edges, so $H\cap V_n\cong(\ast_{j=1}^{2n}C)*\Z$. Grushko's theorem gives
$$r(H\cap V_n)-r(V_n)=(4n+1)-(3n+1)=n.$$
This gives a fixed independent and compressed $H$ with normalized excess $1/2$ along a family of normal finite index test groups. Taking $n=3^i$ gives a descending chain, since reducing $\Z/(2\cdot 3^{i+1})$ modulo $2\cdot 3^i$ gives the preceding map. Every $V_n$ contains $C$, so the chain does not satisfy the trivial-intersection hypothesis of the rank-gradient theorem.

\begin{proposition}\label{slow}
For the compressed independent $H=\langle C,t\rangle$ above, let $f:\mathbb N\to[0,\infty)$ satisfy $f(d)/d\to0$. There is a descending chain $N_i\trianglelefteq G$ of finite index with $\bigcap_i N_i=1$ and $HN_i=G$ such that, writing $d_i=[G:N_i]$ and $E_i=r(H\cap N_i)-r(N_i)$,
$$E_i\longrightarrow\infty,~E_i/d_i\longrightarrow0,~E_i\ge f(d_i)~\mathrm{for~all~sufficiently~large~}i.$$
\end{proposition}
\begin{proof}
Choose a sequence of epimorphisms $q_i:G\to Q_i$ onto finite $5$-groups with descending kernels of trivial intersection. Indeed, full residual freeness reduces residual $5$-finiteness to free groups. For a reduced syllable word $x_{j_1}^{m_1}\cdots x_{j_s}^{m_s}$ in a finite free basis with adjacent indices distinct, send $x_j$ to $1+X_j$ in the ring of noncommutative polynomials over $\F_5$ truncated above degree $\sum_h l_h$, where $l_h=5^{v_5(m_h)}$. Here $v_5$ is the $5$-adic valuation. The lowest positive degree term of $(1+X_{j_h})^{m_h}$ has degree $l_h$ and nonzero coefficient, also for negative $m_h$. Thus $X_{j_1}^{l_1}\cdots X_{j_s}^{l_s}$ has nonzero coefficient in the product, since omitting any syllable gives fewer than $s$ runs. Units with constant term one form a finite $5$-group. Taking the images in successive finite products gives the desired sequence.

Let $p_i=|q_i(A)|$. Since $q_i(a)$ has odd order, $q_i(C)=q_i(A)$ and $q_i(H)=Q_i$. Also $p_i\to\infty$ since $a$ has infinite order and the kernels decrease to $1$. Combine $q_i$ with the cyclic map defining $V_n$, where $n$ is a power of three. Both $G$ and $H$ map onto the full product by coprimality of the orders. The images of $A$ and $C$ have orders $2p_i$ and $p_i$, respectively.

Let $N$ be the product kernel and $d=2n|Q_i|$. In both quotient graphs the edge count is $d$ and all vertex groups have rank two. The vertex counts are $d/(2p_i)$ for $N$ and $d/p_i$ for $H\cap N$. A connected graph with $v$ such vertices and $d$ trivial edges gives generator rank $2v+(d-v+1)=d+v+1$.
Hence
$$r(H\cap N)-r(N)=d/(2p_i)=n[Q_i:q_i(A)].$$
For each $i$ choose a power $n_i$ of three, strictly larger than the preceding one, such that
$$\frac{f(2n_i|Q_i|)}{2n_i|Q_i|}\le \frac{1}{2p_i}.$$
The kernels $N_i=V_{n_i}\cap\ker q_i$ decrease to $1$. The formula above gives $E_i\ge n_i$, $E_i/d_i=1/(2p_i)\to0$ and $E_i\ge f(d_i)$. Here $B_G(H)=G$ and $\delta_G(H)=0$, in agreement with Theorem \ref{rank}.
\end{proof}

\paragraph{Independence without compression.}
For $H=\langle A,tAt^{-1}\rangle=A*tAt^{-1}$, abelianization gives rank four, while $G$ has rank three. Its image contains $e(a)$ and $(1-tat^{-1})e(t)+t e(a)$, hence has rank two, equal to $c(H)$.

\paragraph{Compression without independence.}
Put $v=btb$. The images of $a,t,v$ in rational abelianization are independent. The elements $a,t,v$ freely generate a subgroup of rank three. Indeed expand a reduced word in $\langle a,t\rangle*\langle v\rangle$, writing each $v$-power letter by letter. Between consecutive marked $t^{\pm1}$ coming from the $v$-letters the intervening expression is $b^\epsilon w b^\eta$ with $w\in\langle a,t\rangle$. If $w$ contains $t$ in reduced form, the flanking $A$-syllables have nonzero $b$-coordinate. If $w=a^j$ the expression is $a^jb^{\epsilon+\eta}$, nontrivial since $j=0$ with opposite signs is excluded. At the ends the outer $b^{\pm1}$ likewise persist. Thus a marked $t$ survives whenever there is one. This proves freeness and gives $c(H)=3>c(G)$. Compression follows from the three homology vectors.

\paragraph{The index-two kernel.}
Call this subgroup $P$. The cover of the wedge of a torus and a circle consists of one double-cover torus and two lifts of the $t$-loop, each closed. Hence $P\cong\Z^2*F_2$ has rank four and $c(P)=3$. This also witnesses non-inertia of the preceding free subgroup, which maps onto $\Z/2$ and meets $P$ in rank five. The table exhausts the possibilities permitted by Theorem \ref{rank}.

\appendix
\section{Congruence control for rational holonomy}\label{padic}

\begin{proposition}
Let $G$ again be the fundamental group of a closed surface of negative Euler characteristic. For every prime $p$ the faithful representation of Lemma \ref{rat} can be chosen with generator representatives in $\GL_2(\Z_{(p)})$ congruent to $I$ modulo $p$, where $\Z_{(p)}$ consists of rationals with denominator prime to $p$. In the nonorientable genus-three construction the first two representatives can be chosen simultaneously arbitrarily close to the given real lifts and to $I$ at $p$.
\end{proposition}
\begin{proof}
In the open neighborhood of Lemma \ref{rat}, choose rational $A',B'$ congruent to $I$ modulo $p^h$ over $\Z_{(p)}$ for any prescribed $h\ge2$. This is possible entrywise because $p^h\Z_{(p)}$ is dense in $\mathbb R$. Then $C'=[A',B']\equiv I\bmod p^h$ and
$$T'=(I+C')/2=I+(C'-I)/2\equiv I\bmod p^{h-1},$$
including at $p=2$. The determinants are units at $p$. Products and inverses retain the congruence when we restrict to any of the surface subgroups in that lemma.
\end{proof}

\end{document}